\documentclass[11pt,a4paper]{amsart}
\usepackage{latexsym}
\usepackage{graphicx}
\usepackage{subfig}
\usepackage{caption}
\usepackage{float}
\usepackage{enumerate}
\usepackage[top=3.2cm,bottom=3.8cm,left=3cm,right=2cm]{geometry}
\usepackage{mathrsfs}
\usepackage{amssymb}
\usepackage{amsbsy}
\usepackage[unicode=false,colorlinks,urlcolor=blue,linkcolor=blue,citecolor=blue,pagebackref]{hyperref}
\AtBeginDocument{%
  \setlength{\abovedisplayskip}{6.25pt plus 2pt minus 2pt}%
  \setlength{\belowdisplayskip}{6.25pt plus 2pt minus 2pt}%
  \setlength{\belowdisplayshortskip}{4.25pt plus 2pt minus 2pt}}
\newtheorem{theorem}{Theorem}[section]
\newtheorem{lemma}[theorem]{Lemma}
\newtheorem{corollary}[theorem]{Corollary}
\newtheorem{definition}[theorem]{Definition}
\newcommand{\ProofStep}[2]{\par\addpenalty{-100}\smallskip\noindent
  \textbf{Step #1.}\enspace #2.\enspace\ignorespaces}
\theoremstyle{definition}
\newtheorem{example}[theorem]{Example}

\numberwithin{equation}{section}

\hypersetup{pdftitle={The Equality Cases of the Aleksandrov--Fenchel Inequality},pdfauthor={Ge Xiong and Du Zou},pdflang={en}}
\DeclareMathOperator{\supp}{supp}
\DeclareMathOperator{\spanop}{span}
\DeclareMathOperator{\conv}{conv}
\DeclareMathOperator{\vol}{Vol}
\newcommand{\R}{\mathbb R}
\newcommand{\CC}{\mathcal C}
\newcommand{\HH}{\mathcal H}

\newcommand{\FormF}{\mathsf{F}}
\newcommand{\FormG}{\mathsf{G}}
\newcommand{\FormP}{\mathsf{P}}
\newcommand{\FormS}{\mathbb{S}}
\newcommand{\FormL}{\mathcal{L}}
\newcommand{\FormV}{\mathsf{V}}
\newcommand{\QQ}{\mathsf{Q}}
 \newcommand{\SSS}{\mathsf{S}}
 \newcommand{\CCC}{\mathrm{C}}
 \newcommand{\LLL}{\mathrm{L}}
  \newcommand{\III}{\mathsf{I}}
 \newcommand{\HHH}{\mathsf{H}}

\makeatletter
\renewcommand{\section}{\@startsection{section}{1}%
  \z@{18pt}{.5\linespacing}{\normalfont\scshape\centering}}
\renewcommand{\subsection}{\@startsection{subsection}{2}%
  \z@{12pt plus 3pt minus 2pt}{5pt}{\normalfont\bfseries}}
\makeatother

\makeatletter
\newcommand{\ps@firstcontact}{%
  \ps@plain
  \def\@oddfoot{\vtop{%
    \setbox0=\hbox{\normalfont\footnotesize
      Email: xiongge@tongji.edu.cn; zoudu@wust.edu.cn.}%
    \hrule width\wd0 height 0.4pt
    \vskip 5pt
    \box0
    \vskip 8pt
    \hbox to\textwidth{\hfil\normalfont\small\thepage\hfil}}}%
  \let\@evenfoot\@oddfoot}
\makeatother

\begin{document}
\thispagestyle{firstcontact}
\begin{center}
{\large\bfseries The equality cases of the Aleksandrov--Fenchel inequality}
\end{center}

\vskip 15pt
\begin{center}
\small
{\bfseries Ge\hspace{0.8em}Xiong\textsuperscript{1}\qquad and\qquad Du\hspace{0.8em}Zou\textsuperscript{2}}\\[1\baselineskip]
\textsuperscript{1}School of Mathematical Sciences, Tongji University, Shanghai 200092, PR. China\\[5pt]
\textsuperscript{2}Department of Mathematics, Wuhan University of Science and Technology,
Wuhan 430081, PR. China
\end{center}

\vskip 13pt
\begin{center}
\begin{minipage}{14cm}
\textbf{Abstract:} We give a complete geometric characterization of the equality cases of the
Aleksandrov--Fenchel inequality for arbitrary convex bodies in \(\R^n\).
This settles a classical problem in convex geometry posed by
Aleksandrov in 1937. For reference bodies with nonempty interiors,
we establish a quantitative stability estimate.


\end{minipage}
\end{center}

\section{\normalfont\bfseries Introduction}

Let $K,L,C_1,\ldots,C_{n-2}$ be convex bodies (nonempty compact convex sets)
in $\R^n$, $n\ge2$, and write $\CC=(C_1,\ldots,C_{n-2})$.
At the core of convex geometry  lies the excellent Aleksandrov--Fenchel inequality, which states that
\begin{equation}\label{AF}
 \FormV_n(K,L,\CC)^2\ge \FormV_n(K,K,\CC)\,\FormV_n(L,L,\CC),
\end{equation}
where $\FormV_n$ denotes mixed volume. We refer to Section~\ref{sec:pre}
for the definitions of mixed volume, mixed area measure and the other
geometric notions used below.

Minkowski~\cite{Min} first proved~\eqref{AF} in $\mathbb{R}^3$ in 1903.
Fenchel~\cite{Fen} announced a proof in arbitrary dimension in 1936
but he did not publish it. In 1937,  Aleksandrov~\cite{Ale,AleWorks}
independently proved the general inequality. In the framework of convex geometry, the Aleksandrov--Fenchel inequality provides  a significant broadening of the classical isoperimetric inequality. As an illustration, note that the Aleksandrov--Fenchel inequality yields a family of  isoperimetric inequalities between quermassintegrals:
\[
W_i(K)^2\ge W_{i-1}(K)W_{i+1}(K)\quad {\rm for}\ 1\le i<n.
\]
From this viewpoint, a complete understanding of the Aleksandrov--Fenchel inequality deals with not only the inequality but also  the associated extremum problem: which bodies minimize   $W_i(K)$ when  $W_{i-1}(K)$ and $W_{i+1}(K)$ on the right hand are both fixed? As commented in  \cite{SVH}, the extremum problems associated with more general cases of the Aleksandrov--Fenchel inequality  possess a rich and intricate structure. Characterizing these extremals is a long-standing open
problem in general dimension ~\cite[p.~80]{AleWorks}, which asks the following:

\emph{Under what sufficient and necessary condition does equality hold in \eqref{AF}?}

In 1943, Bol~\cite{Bol} settled the case $C_1=\cdots=C_{n-2}=K$
for full-dimensional $K$ and $L$. In 1985, Schneider~\cite{Sch85}
conjectured that, for full-dimensional bodies, equality can be characterized
by the coincidence of the supporting hyperplanes of $K$ and a homothetic
copy of $L$ in certain extreme normal directions. Ewald~\cite{Ewald}
observed that this criterion may fail for lower-dimensional reference bodies.
Schneider obtained equality conditions for zonoids under symmetry
assumptions~\cite{Sch88}, for smooth reference bodies~\cite{Sch90}
and for strongly isomorphic simple polytopes~\cite{Sch94}.
Ewald and Tondorf~\cite{ET} studied the case of reference polytopes
lying in a common hyperplane.

Shenfeld and van Handel~\cite{Duke} settled the equality problem for
Minkowski's quadratic inequality, where $C_1=\cdots=C_{n-2}$.
A major advance came in 2023, when they classified all equality cases
for arbitrary reference polytopes~\cite{SVH}. In particular, they identified
the additional summands needed when coincidence of supporting hyperplanes
alone does not characterize equality. As an application, they determined
the equality cases in Stanley's log-concavity inequality for the number of
linear extensions of a finite partially ordered set in which a given element
occupies a prescribed position (see Stanley~\cite{Stanley} and~\cite[Section~15]{SVH}).
Hug and Reichert~\cite{HR}
subsequently treated supercritical collections of macroids and smooth bodies.

Building on the work of Shenfeld and van Handel, we give a complete geometric characterization of the equality cases of the
Aleksandrov--Fenchel inequality for arbitrary convex bodies in \(\mathbb{R}^n\).

Before outlining our results, we briefly survey the notation and terminology.
As usual, write $\FormS^{n-1}$ and $B$ for the unit sphere and ball  in $\mathbb{R}^n$ respectively, and write $\kappa_n$ for the volume of $B$. For $x$ and $y$ in $\mathbb{R}^n$, write $\langle x, y\rangle$ for their standard inner product. Each point $x\in\mathbb{R}^n$ defines the linear function  $\ell_x(u) :=\langle x,u\rangle$.  For a convex body $K$, write $h_K$ for its support function. For convex bodies $C_1, \ldots, C_{n-1}$, write $\SSS_{C_1, \ldots, C_{n-1}}$ for their mixed area measure defined in $\mathbb{R}^n$. For a subspace $E$ of $\mathbb{R}^n$, denote by $\FormP_E$ the  orthogonal projection onto $E$, by $\FormS(E)$ the unit sphere in $E$, and by $\FormV_E$ the mixed volume in $E$. For convex bodies $K_1, \ldots, K_{d-1}$ in $E$ with $d=\dim E$, write $\SSS^{E}_{K_1, \ldots, K_{d-1}}$ for their mixed   area measure defined in $E$.

Write $[m]=\{1,\ldots,m\}$ for $m\ge1$ and $[0]=\varnothing$.
For a collection $\CC=(C_1,\ldots,C_m)$ and $I\subseteq[m]$,
write $\CC_I=(C_i)_{i\in I}$ and denote its direction space by
\[
 \FormL_I :=\sum_{i\in I}\spanop(C_i-C_i),\qquad \FormL_\varnothing :=\{0\}.
\]
For the reference collection ($m=n-2$), we say that $\CC$ is \emph{critical} if
\[
 \dim \FormL_I\ge |I|+1\quad {\rm for\ nonempty}\  I\subseteq [n-2],
\]
 and \emph{supercritical} if
\[
 \dim \FormL_I\ge |I|+2\quad {\rm for\ nonempty}\  I\subseteq [n-2].
\]
A nonempty set $I$ is critical if $\dim\FormL_I=|I|+1$.
Maximality of a critical set is understood with respect to inclusion.
We are now in a position to state our first result.

\begin{theorem}\label{main}
Let $\CC=(C_1,\ldots,C_{n-2})$ be a critical but not supercritical collection
of convex bodies in $\R^n$, each containing the origin in its relative interior.
Let $J_1,\ldots,J_s$ be the maximal critical sets and put $E_i=\FormL_{J_i}$.
For convex bodies $K,L$ with $\FormV_n(K,L,\CC)>0$, put
$a=\FormV_n(K,B,\CC)/\FormV_n(L,B,\CC)$. Then
\[
\FormV_n(K, L, \mathcal{C})^2=\FormV_n(K, K, \mathcal{C}) \FormV_n(L, L, \mathcal{C})
\]
if and only if there exist $x\in\R^n$ and pairs of convex bodies $M_i,N_i\subseteq E_i$,
$i\in[s]$, satisfying the following conditions:
\begin{enumerate}
\item $\FormV_{E_i}(M_i,\CC_{J_i})=\FormV_{E_i}(N_i,\CC_{J_i})$ for each $i\in[s]$.
\item Writing $\phi_i=h_{M_i}-h_{N_i}$ on $E_i$, we have
\[
 h_K(u)-ah_L(u)=\ell_x(u)+\sum_{i=1}^s\phi_i(\FormP_{E_i}u)
 \qquad (u\in\supp\SSS_{B,\CC}).
\]
\end{enumerate}
 \end{theorem}
Geometrically, condition (2) means that $K+\sum_i N_i$ and
$aL+x+\sum_i M_i$ have the same supporting hyperplanes in all
directions of $\supp\SSS_{B,\CC}$. The pairs $(M_i,N_i)$ need not be unique.
However, one can impose the following normalization, under which $x$ and
the restrictions of $\phi_i$ to $\supp\SSS^{E_i}_{\CC_{J_i}}$ are uniquely determined:
\[
 \int_{\FormS(E_i)} z\phi_i(z)\,d\SSS^{E_i}_{\CC_{J_i}}(z)=0
 \qquad (i\in[s]).
\]

If $\CC$ is supercritical and $\FormV_n(K,L,\CC)>0$, equality in~\eqref{AF}
holds if and only if, with $a$ as above, there exists $x\in\R^n$ such that
\[
 h_K-ah_L=\ell_x\quad\text{on }\supp\SSS_{B,\CC}.
\]
For $n\ge3$ we deduce this assertion immediately after Lemma~\ref{u:limit}.
For $n=2$ the assertion follows from Lemma~\ref{pre:kernel} and the Fourier argument in Section~\ref{sec:proof}.
After translations of the reference bodies and the dimension reduction in Section~\ref{sec:pre}, this criterion
and Theorem~\ref{main} cover all cases of positive mixed volume.
If $\FormV_n(K,L,\CC)=0$, equality follows from~\eqref{AF} and nonnegativity.

For full-dimensional reference bodies we obtain a quantitative estimate.
Extending mixed volumes by multilinearity to differences of support functions, write
\[
 \QQ(f,g)=\FormV_n(f,g,\CC),\qquad \FormF(f,g)=\QQ(f,g)/\kappa_n.
\]
For a difference $f$ of support functions, define
\[
 D_{\FormF}(f)=|\FormF(f,B)|+\sqrt{[-\FormF(f,f)]_+}\quad {\rm and}\quad
 T_{\FormF}(f)=\sup_{N\subseteq B}\FormF(|f|,N),
\]
where $[t]_+ :=\max\{t,0\}$ and the supremum is taken over all convex
bodies $N$ contained in $B$.
\begin{theorem}\label{s:stability}
Let $n\ge3$ and $B\subseteq C_i\subseteq RB$ for $1\le i\le n-2$.
Then every difference $f$ of support functions satisfies
\[
 \min_{x\in\R^n}T_{\FormF}(f-\ell_x)\leq K_{n-2}D_{\FormF}(f).
\]
One may take $M=R^n$, $K_0=4$, and
$K_{j+1}=68RM^4K_j+23M^3$.
In particular, if $f$ belongs to the kernel of ${\FormF}$, then $f=\ell_x$
on $\supp \SSS_{B,\CC}$ for some $x\in\R^n$.
\end{theorem}
We outline the proof of Theorem~\ref{main}. By \cite[Lemma 2.5]{SVH},
equality in~\eqref{AF} is equivalent to $f=h_K-ah_L\in\ker\QQ$.
Sufficiency follows from~\eqref{f:product}, translation invariance and
the support inclusion in Section~\ref{sec:pre}. We explain the proof of necessity.

Firstly, we extract the contributions of the critical subspaces. Using
the mixed fiber body formula of Esterov and Khovanskii~\cite{EK,Esterov},
we construct functions $\varphi_i=h_{M_i}-h_{N_i}$ satisfying condition~(1) so that
\[
 g=f-\sum_{i=1}^s\varphi_i\circ\FormP_{E_i}
\]
is still in the kernel when the measures $\SSS^{E_i}_{\CC_{J_i}}$ are simultaneously replaced
by finite centered nonnegative measures supported on $\supp \SSS^{E_i}_{\CC_{J_i}}$
whose supports span $E_i$. The same $g$ works for every such choice.
The passage from one replacement to several rests on the strict
positivity of the mixed volume pairing of the unit balls of two
distinct maximal critical subspaces (Lemma~\ref{f:replace}).

Next, we  choose discrete replacements which preserve the error of
the best linear approximation $\ell_{x_*}$ to $g$ in $\LLL^2(\SSS_{B, \CC})$.
Let
\[r=g-\ell_{x_*}.\]
 Note that by the mixed fiber formula and Carath\'eodory's
theorem, we can find a new mixed area measure $S$ such that
$\int ur\, dS=\int ur\,d\SSS_{B, \CC}=0$ and $\int r^2 dS=\int r^2\,d\SSS_{B, \CC}$ (see~\eqref{preserve}).
Thus, if $g=\ell_y$ on $\supp S$, then
\[
 \int r^2\,d\SSS_{B, \CC}=\int r^2\,dS
 =\left\langle y-x_*,\int ur(u)\,dS(u)\right\rangle=0.
\]
From the continuity we see that
\[
g=\ell_{x_*}\quad {\rm on}\ \supp \SSS_{B, \CC}.
\]
It is noted that the argument
requires neither convergence of supports nor a bound uniform over
the discrete replacements.

It remains to verify the  linearity on $\supp S$. The critical measures
are realized by polytopes, but the remaining bodies are arbitrary.
For their polytopal approximations we require an estimate which is independent of
the varying normal fans. For such an aim, we adapt the local argument of Shenfeld and
van Handel~\cite[Theorem 4.3]{SVH} to near equality. Minimizing a
quadratic functional of the values on the rays gives an Euler equation.
This allows us to sum the facet inequalities with weight $h_P-h_A\ge0$
and transfer the estimate from a fixed inscribed simplex $A$ to a
varying outer polytope $P$ (Lemma~\ref{u:bound}). We use the classification in~\cite[Theorem 13.1]{SVH} only for the fixed polytopal tuple.
Since $g$ is still in the kernel when we adjust the weights on the
discrete supports, Lemma~\ref{u:limit} will confirm the desired linearity.

Perturbing one measure $\SSS^{E_i}_{\CC_{J_i}}$ at a time yields uniqueness even when the
sum of the $E_i$ is not direct. The construction also yields two
criteria that avoid a search over the pairs $(M_i,N_i)$.
For the complexity of deciding equality for polytopes, see Chan
and Pak~\cite{CP}.

\bigbreak

The proof of Theorem~\ref{s:stability} is independent of that of Theorem ~\ref{main}. When the
reference bodies $\CC$ are all equal to the unit ball, we separate the constant and linear
terms, and then use the spectral gap on the sphere $\FormS^{n-1}$. The main step is to
derive the estimate for $(P,\mathcal R)$ from that for $(B,\mathcal R)$
with constants depending only on the constants $n $ and $R$. Denote the corresponding normalized
forms by $\FormF,\FormG$.

Assume first that $f$ and the support functions of the reference
bodies are all of class $\CCC^\infty$, and that the latter have positive definite
matrices of radii of curvature. Subtracting
a multiple of $h_P$ from $f$, we obtain $Y$ with $\FormF(Y,P)=0$.
For the spherical operator $\mathcal A$ associated with $\FormF$
as in~\cite{Bochner,Duke}, let $u$ be the spectral projection of $Y$
for $-\mathcal A$ on $[0,1]$ and let $z=Y-u$. We then apply induction to
$u$ and estimate $z$ directly. After integrating Aleksandrov's pointwise
mixed discriminant inequality with weight $h_P-1\ge0$ and using
spectral orthogonality, we see that
\[
 \FormG(u,u)\ge-2r\quad {\rm and}\quad
 \|z\|_{\LLL^2(\mu)}^2\le-\FormF(z, z)\le r,
\]
where $r=-\FormF(Y,Y)$. (See Lemma~\ref{s:split}.) These bounds, in terms of $D_{\FormF}(f)$,  provide estimates for $D_{\FormG}(u)$
and $T_{\FormF}(z)$. In order to retain the translation
$x$ furnished by induction, we use symmetry,
\[
 \FormF(|u-\ell_x|,B)=\FormG(|u-\ell_x|,P)
 \le R\,T_{\FormG}(u-\ell_x),
\]
and the identity $\FormF(|Y-\ell_x|,|Y-\ell_x|)=-r$
(Lemma~\ref{pre:abs}). Then the recurrence follows from~\eqref{s:cs}.
Since its constants are independent of curvature bounds,  we can pass
to the limit by smooth approximation. Corollary~\ref{s:deficit}
expresses the resulting estimate in terms of the deficit in~\eqref{AF}.

\bigbreak

This article is organized as follows. Necessary notation and basic facts are provided in  Section~\ref{sec:pre}. In Section~\ref{sec:lemmas}
we prove the replacement lemma and the estimates for mixed volume forms.
Section~\ref{sec:proof} presents the complete proofs of both theorems and examples.

\medskip
\noindent\textbf{Acknowledgements:} The authors  thank Dr.~Kaiwen Yang for many helpful discussions.

\section{\normalfont\bfseries Preliminaries}\label{sec:pre}
\subsection{Basic facts from convex geometry}
We follow Schneider~\cite{Schneider} and Shenfeld and van Handel~\cite{SVH}.
For each convex body $K$, its support function
\[h_K(u) :=\max_{x\in K}\langle x,u\rangle\] determines the supporting
hyperplane $\langle x,u\rangle=h_K(u)$ with outer unit normal $u$.
A homothety of $K$ is $aK+x$ with $a>0$.

Let $C_1, \ldots, C_m$ be convex bodies. For all $t_1, \ldots, t_m \ge0$, the convex body
\[
t_1 C_1+\cdots+t_m C_m:=\left\{ t_1 x_1+\cdots+t_m x_m: x_j\in C_j \ {\rm for}\ j=1, \ldots, m \right\}
\]
is known as a  Minkowski combination of $C_1, \ldots, C_m$. Minkowski's polynomial
formula~\cite[Chapter~5]{Schneider} defines the mixed volume $\FormV_n$
as the unique symmetric function satisfying
\[
 \vol_n\Big( t_1 C_1+\cdots+t_m C_m \Big)
 =\sum_{i_1, \ldots, i_n=1}^m
 t_{i_1}\cdots t_{i_n} \FormV_n(C_{i_1},\ldots, C_{i_n}).
\]
The following facts are known.
\begin{lemma}
Let $C, C', C_1, \ldots, C_n$ be convex bodies in $\mathbb{R}^n$.
\begin{enumerate}
\item $\FormV_n(C, \ldots, C)=\vol_n(C)$.
\item $\FormV_n(C_1, \ldots, C_n)$ is symmetric and multilinear in its arguments.
\item $\FormV_n(C_1, \ldots, C_n)\ge 0$.
\item If $C\subseteq C'$, then $\FormV_n(C, C_1, \ldots, C_{n-1})\le \FormV_n(C', C_1, \ldots, C_{n-1})$.
\item $\FormV_n(C_1+x_1,\ldots,C_n+x_n)=\FormV_n(C_1,\ldots,C_n)$ for $x_1,\ldots,x_n\in\R^n$.
\item $\FormV_n(AC_1, \ldots, AC_n)=|\det A| \FormV_n(C_1, \ldots, C_n)$ for any linear transformation $A: \mathbb{R}^n\to \mathbb{R}^n$.
\end{enumerate}
\end{lemma}

 \begin{lemma}[{\cite[Lemmas 2.2 and 3.8]{SVH}}]\label{pre:rank}
The mixed volume of $n$ convex bodies is positive if and only if
the dimension of the Minkowski sum of each nonempty subfamily is at
least its cardinality. Moreover, if $C_1,\ldots, C_d$ lie in a
$d$-dimensional subspace $E$, $1\le d<n$,   then for any convex bodies $Q_1, \ldots, Q_{n-d}$,
\[
 \binom nd \FormV_n(C_1,\ldots, C_d, Q_1,\ldots, Q_{n-d})
 =\FormV_E(C_1,\ldots, C_d)\FormV_{E^\bot}(\FormP_{E^\bot} Q_1,\ldots,\FormP_{E^\bot} Q_{n-d}).
\]
\end{lemma}

For a collection $\CC=(C_1, \ldots, C_{n-1})$ of convex bodies $C_1, \ldots, C_{n-1}$,  the mixed area
measure $\SSS_{\CC}=\SSS_{C_1,\ldots, C_{n-1}}$ is the unique finite
nonnegative Borel measure on $\FormS^{n-1}$ such that, for every convex body $K$,
\[
 \FormV_n(K, C_1, \ldots, C_{n-1})=\frac1n\int_{\FormS^{n-1}}h_K\, d\SSS_{C_1, \ldots, C_{n-1}}.
\]
The following facts are known.
\begin{lemma}
Let $C, C_1, \ldots, C_{n-1}$ be convex bodies in $\mathbb{R}^n$.
\begin{enumerate}
\item $\SSS_{C_1, \ldots, C_{n-1}}$ is symmetric and multilinear in its arguments.
\item $\SSS_{C_1, \ldots, C_{n-1}}=\SSS_{C_1+x_1, \ldots, C_{n-1}+x_{n-1}}$ for $x_1, \ldots, x_{n-1}\in\mathbb{R}^n$.
\item $\SSS_{C_1, \ldots, C_{n-1}}$ has its centroid at the origin, i.e.,
\[
\int_{\mathbb{S}^{n-1}} u d\SSS_{C_1, \ldots, C_{n-1}}(u)=0.
\]
\end{enumerate}
\end{lemma}

Hausdorff convergence of convex bodies is equivalent to uniform convergence
of their support functions on $\FormS^{n-1}$. We recall the following
continuity properties (see \cite[Chapter~5]{Schneider}).
\begin{lemma}\label{pre:weak-convergence}
For each $i\in[n]$, let $C_i^{(k)}$ converge to $C_i$ in the Hausdorff metric.
Then, as $k\to\infty$,
\[
 \FormV_n(C_1^{(k)},\ldots,C_n^{(k)})\longrightarrow \FormV_n(C_1,\ldots,C_n)
\]
and
\[
 \SSS_{C_1^{(k)},\ldots,C_{n-1}^{(k)}}\longrightarrow
 \SSS_{C_1,\ldots,C_{n-1}}\quad\text{weakly}.
\]
\end{lemma}

 Recall that for a convex body $K$, the mixed area measure  $\SSS_{K, \ldots, K}$ is precisely the classical Aleksandrov--Fenchel-Jessen surface area measure $S_K$ of $K$.
If $K$ is of full dimension (i.e., it has nonempty interior), then for a Borel $\omega\subseteq \mathbb{S}^{n-1}$, the measure $S_K(\omega)$ is the area of the
boundary points whose unique outer unit normals belong to $\omega$.
By Minkowski's existence theorem~\cite[Chapter~8]{Schneider}, for a
finite nonnegative Borel measure $\mu$ on $\FormS^{n-1}$, if it has centroid at the origin and its
 support spans $\R^n$, then it is the surface area measure of a full-dimensional
convex body, unique up to translation. If in addition $\supp\mu$ is finite, the body is a polytope.

We identify each convex body with its support function and extend
$\FormV_n$ and $\SSS$ by multilinearity to
\[
 \HH=\{h_K-h_L:K,L\text{ are convex bodies in }\R^n\}.
\]
We identify functions in $\HH$ with their restrictions to $\FormS^{n-1}$,
using positive homogeneity of degree one to recover their values on $\R^n$.
To be more specific, consider a fixed collection $\CC=(C_1, \ldots, C_{n-2})$ of convex bodies. For $f\in \HH$  with representation $f=h_K-h_L$ for some pair $(K, L)$ of convex bodies,  define
\[
\SSS_{f, \CC}=\SSS_{K, \CC}-\SSS_{L, \CC},
\]
and for each convex body $C$, define
\[
\FormV_n(f,C,\CC)=\FormV_n(K,C,\CC)-\FormV_n(L,C,\CC),
\]
which implies that $\FormV_n(f, C, \CC)=\FormV_n(C, f, \CC)$. Moreover, for $g\in\HH$ with $g=h_M-h_N$ for some pair $(M, N)$ of convex bodies, define
\[
\FormV_n(g, f, \CC)=\FormV_n(M, f, \CC)-\FormV_n(N, f, \CC).
\]
Note that the extension of both mixed volume and mixed area measure are still symmetric and multilinear, but are not necessarily nonnegative. A fundamental fact is the following.
\begin{lemma}
Any $f\in \CCC^2(\FormS^{n-1})$ is a difference of support functions; in other words,
\[
\CCC^2(\FormS^{n-1}) \subseteq \HH.
\]
Thus $\HH$ is uniformly dense in $\CCC(\FormS^{n-1})$.
For $f\in\HH$, the measure $\SSS_{f,\CC}$ is a finite signed measure.
\end{lemma}

With $w\in \CCC^2(\FormS^{n-1})$ we associate the curvature operator
\[H_w=\nabla^2_{\FormS^{n-1}}w+w\,\mathrm{id}
\]
on each tangent space.  In particular, if $w$ is the support function of a full-dimensional convex body $K$,
 this is the matrix of
radii of curvature of the boundary $\partial K$ of $K$; in other words,
\[
d\SSS_{w, \ldots, w}=dS_K=\det H_w d\sigma,
\]
with $\sigma$ denoting the spherical surface measure. On the other hand, denote by $\det$ the symmetric multilinear polarization
of the usual determinant such that $\det (A,\ldots, A)=\det A$. Then, for functions $w_1, \ldots, w_{n-1}\in \CCC^2(\FormS^{n-1})$ with $H_{w_i}>0$,  polarizing the density
\[\det H_{\sum_{i=1}^{n-1} t_i w_i} \]
for all $t_1, \ldots, t_{n-1} \ge 0$,
  we see that
\[
 d\SSS_{w_1,\ldots,w_{n-1}}
 =\det(H_{w_1},\ldots, H_{w_{n-1}})\,d\sigma,
\]
See ~\cite[Sections 2-3]{Bochner}.

We will require Aleksandrov's mixed discriminant inequality~\cite{AleWorks}
as in~\cite[Theorem 1.3]{Bochner}. Assume  $n\ge 3$, consider fixed
positive definite symmetric matrices $A_3,\ldots, A_{n-1}$ of order $n-1$, and
let
\[\mathfrak d(A, P)=\det (A, P, A_3,\ldots, A_{n-1})\]
for matrices $A$ and $P$ of order $n-1$. Then, Aleksandrov's mixed discriminant inequality is stated by the next lemma.
\begin{lemma}
As $\mathfrak d(A, P)$ defined above, if
$A$ is symmetric and $P$ is positive definite symmetric, then
\[\mathfrak d(A,P)^2\ge\mathfrak d(A,A)\mathfrak d(P,P).\]
\end{lemma}

Consider a fixed collection $\CC=(C_1, \ldots, C_{n-2})$ of convex bodies. Then,
by~\cite[Lemma 2.4]{SVH},
\[
 \supp \SSS_{K,\CC}\subseteq\Gamma :=\supp \SSS_{B,\CC}\qquad\text{for every convex body}\ K.
\]
For the description of the support of mixed area measures in terms of
extreme normal directions, see Hug and Reichert~\cite{HRsupport} and
van Handel and Wang~\cite{VW}.
To recover $\Gamma$ directly from surface area measures, proceed as follows.
For an open cap $U$, define \[A_U(Z)=S_Z(U),\]
and let $q=n-1$ and $(D_1,\ldots,D_q)=(B,\CC)$. Then there holds the following reformulation
\[
\SSS_{B, \CC}(U)=\frac{1}{q!}\sum_{I\subseteq[q]}(-1)^{q-|I|}
 A_U\Big(B+\sum_{j\in I}D_j\Big).
\]
Indeed, the alternating sum extracts the coefficient of $t_1\cdots t_q$
in $A_U(B+\sum_j t_jD_j)$. Thus $u\in\Gamma$ precisely when the sum
is positive for every open cap centered at $u$.

We also require a series of facts of extremality of convex bodies; see~\cite[Section~2.2]{Schneider}
and~\cite[Definitions~14.4, 14.7 and 14.12]{SVH}.
Let $K$ be a convex body. For  $u\in\FormS^{n-1}$, the exposed face $F(K, u)$ in direction $u$ is given by
\[F(K,u)=\{x\in K:\langle x,u\rangle=h_K(u)\}.\]

For a point  $x\in K$, the normal cone $N(K, x)$ of $K$ at $x$ is given by
\[
N(K, x)=\{v:\langle x, v\rangle=h_K(v)\}\cup\{0\}.
\]
 For $0\le r\le n-1$, a unit vector $u$ is
$r$-extreme for $K$ if it cannot be represented  as the sum of $r+2$
linearly independent vectors in a single $N(K, x)$. For full-dimensional
$L\subseteq K$, the body $K$ is called a $p$-tangential body of $L$, $0\le p\le n-1$, if
$h_K=h_L$ in every $(n-1-p)$-extreme direction of $K$.
A cap body of a ball is a $1$-tangential body of that ball.

For a polytope, its normal fan consists of its  normal cones taken at relative interior points
of its nonempty faces. Polytopes with the same
fan are strongly isomorphic. The normal fans of finitely many polytopes
admit a common refinement by the fan of a simple $n$-polytope ($n$
facets at each vertex). For a collection $\mathcal{P}=(P_1,\ldots, P_{n-1})$ of polytopes, if their support functions are linear on each
cone of this fan, then their mixed area measure $\SSS_{\mathcal{P}}$ is concentrated on its
unit ray directions $\xi$. For such a direction $\xi$, one has
 \[\SSS_{\mathcal{P}}(\{\xi\})=\FormV_{\xi^\perp}(F(P_1,\xi),\ldots, F(P_{n-1},\xi)),\] where the
faces are translated into $\xi^\perp$. See~\cite[Lemmas 3.4 and 5.1 and their proofs]{SVH}.

\subsection{Dimension reduction and the central problem}

If $\FormV_n(K,L,\CC)=0$, equality in~\eqref{AF} is automatic.
Suppose henceforth that $\FormV_n(K,L,\CC)>0$. By Lemma~\ref{pre:rank},
$\CC$ is subcritical, that is,
\[
 \delta(J):=\dim\FormL_J-|J|\ge0\qquad(J\subseteq[n-2]).
\]
Since $\FormL_{I\cup J}=\FormL_I+\FormL_J$ and
$\FormL_{I\cap J}\subseteq\FormL_I\cap\FormL_J$, the dimension formula gives
\[
 \delta(I\cup J)+\delta(I\cap J)\le\delta(I)+\delta(J).
\]
Thus the sets on which $\delta$ vanishes are closed under union and have
a largest member $J_{\max}$. If $J_{\max}=\varnothing$, then $\CC$ is
already critical. Otherwise put $k=|J_{\max}|$ and $E=\FormL_{J_{\max}}$.
Translate the bodies indexed by $J_{\max}$ into $E$, which has dimension $k$.

Identify $E^\perp$ with $\R^d$, where $d=n-k$, and put $P=\FormP_{E^\perp}$,
$K'=PK$, $L'=PL$ and $\CC'=(PC_i)_{i\in[n-2]\setminus J_{\max}}$.
By Lemma~\ref{pre:rank}, for $X,Y\in\{K,L\}$,
\[
 \FormV_n(X,Y,\CC)=
 \frac{\FormV_E(\CC_{J_{\max}})}{\binom nk}
 \FormV_d(PX,PY,\CC'),\qquad \FormV_E(\CC_{J_{\max}})>0.
\]
The same positive factor occurs in all three mixed volumes. Hence equality
in~\eqref{AF} is equivalent to
\[
 \FormV_d(K',L',\CC')^2=
 \FormV_d(K',K',\CC')\FormV_d(L',L',\CC'),
\]
where $\FormV_d(K',L',\CC')>0$. For every nonempty
$J\subseteq[n-2]\setminus J_{\max}$, maximality gives
$\delta(J\cup J_{\max})\ge1$. Consequently,
\[
 \dim P\FormL_J=\dim\FormL_{J\cup J_{\max}}-k\ge |J|+1.
\]
Thus $\CC'$ is critical in $E^\perp$. Returning to the notation $n,K,L,\CC$
in the reduced space, we arrive at the following problem.
{
  \par\medskip\noindent
  \textbf{Central Problem.} \itshape
Given a critical collection $\CC=(C_1,\ldots,C_{n-2})$ in $\R^n$, characterize the pairs of convex bodies $K,L$ satisfying
\[
\FormV_n(K, L, \CC)^2=\FormV_n(K, K, \CC) \FormV_n(L, L, \CC)>0.
\]
  \par\medskip
}

Focusing on the central problem, two mutually exclusive cases arise. One is that the collection $\CC$ is critical but not supercritical. The other is that the collection $\CC$ is supercritical. For a comprehensive understanding, we briefly review the concept proposed by Shenfeld and van Handel \cite[Definitions~9.1 and 2.14]{SVH}.
\begin{definition} Let $\CC=(C_1, \ldots, C_m)$ be any collection of convex bodies.
\begin{enumerate}
\item $J\subseteq [m]$ is called $\CC$-critical if $\dim\mathcal{L}_{J}=|J|+1$.
\item $J\subseteq [m]$ is called $\CC$-maximal if it is $\CC$-critical and there is no $\CC$-critical set $J'\supsetneq J$.
\end{enumerate}
When $m=n-2$, we call these sets critical and maximal critical, respectively.
\end{definition}

For a critical collection $\CC$, submodularity implies that the union of two
intersecting critical sets is critical. This observation is due to
Panov~\cite[Lemma~6]{Panov} (see also~\cite[Lemma~9.2]{SVH}).
Hence the maximal critical sets
$J_1,\ldots,J_s$ are pairwise disjoint, and every critical set is contained
in exactly one of them. Write $E_i=\FormL_{J_i}$. For $i\ne j$ we have
$E_i\cap E_j=\{0\}$, since $\delta(J_i\cup J_j)\ge2$. The sum of all the
$E_i$ need not be direct (see \cite[p.~142]{SVH}).
If $\CC$ is supercritical, we put $s=0$ and interpret empty sums as zero.
We call an index $j$ outside $\bigcup_i J_i$ \emph{free}, and the corresponding
$C_j$ a free body. If $J$ contains a free index, then $\dim\FormL_J\ge |J|+2$.

\subsection{The kernel criterion for equality}
Consider a fixed collection $\CC=(C_1, \ldots, C_{n-2})$ of convex bodies. Recall that the mixed volume
\[\QQ(f, g)=\FormV_n(f, g, \CC)\quad {\rm for}\ f, g\in \HH.\]
 Clearly, its kernel
\[
\ker \QQ=\{f\in\HH: \QQ(f,\cdot)=0\}=\{f\in\HH: \SSS_{f,\CC}=0\}.
\]
By translation invariance and the support inclusion for mixed area measures, $\ker \QQ$
contains all linear functions and all members of $\HH$ vanishing
on $\supp \SSS_{B, \CC}$.

For positive mixed volume, the classical equality criterion in terms of
proportional mixed area measures goes back to Aleksandrov~\cite{Ale}
and Fenchel and Jessen~\cite{FJ}. We give its equivalent formulation
in terms of $\ker\QQ$ in the following consequence of
Lemmas 2.5, 3.11 and 3.12 in~\cite{SVH}.
\begin{lemma}\label{pre:kernel}
Let $H$ be a positive direction in $\HH$, i.e., a convex body with $b=\QQ(H,H)>0$. Then, the following hold:
\begin{enumerate}
\item  $-\QQ$ is positive semidefinite on $H^{\perp_{\QQ}}=\{y\in\HH: \QQ(y,H)=0\}$.
\item For $y, w \in\HH$,
\begin{equation}\label{CS}
 \left|\QQ(y,w)-\frac{\QQ(y,H)\QQ(w,H)}b\right|
 \le
 \sqrt{\frac{\QQ(y, H)^2}{b}-\QQ(y, y)}\,
 \sqrt{\frac{\QQ(w, H)^2}{b}-\QQ(w, w)}.
\end{equation}
In particular, if $\QQ(y, H)=\QQ(y, y)=0$, then $y\in\ker \QQ$.
\end{enumerate}
Consequently, if $\QQ(K, L)>0$ for a pair $(K, L)$ of convex bodies, then
\[
\QQ(K, L)^2=\QQ(K, K)\QQ(L, L)
\]
 if and only if
$h_K-ah_L\in\ker \QQ$, where $a=\QQ(K,B)/\QQ(L,B)>0$.
\end{lemma}
\begin{proof}
The first assertion follows from \cite[Lemma 3.11]{SVH}. Applying
Cauchy--Schwarz for $-\QQ$ on $H^{\perp_{\QQ}}$ to
\[
 y-\frac{\QQ(y,H)}b h_H\quad\text{and}\quad
 w-\frac{\QQ(w,H)}b h_H
\]
gives~\eqref{CS} and the kernel assertion.
If $\QQ(K,L)>0$, monotonicity and translation invariance give
$\QQ(K,B),\QQ(L,B)>0$. In the equality case $\QQ(L,L)>0$.
For $t=\QQ(K,L)/\QQ(L,L)$, the function $y=h_K-th_L$ satisfies
$\QQ(y,L)=\QQ(y,y)=0$. Thus $y\in\ker\QQ$, and testing against $B$
gives $t=a$. The converse follows by testing against $K$ and $L$.
\end{proof}

\begin{lemma}\label{pre:abs}
If $y\in\HH$, then $|y|\in\HH$ and $\QQ(|y|,|y|)=\QQ(y, y)$.
\end{lemma}

\begin{proof}
Represent $y=h_K -h_L$ for some pair $(K, L)$ of convex bodies, and let  $C=\conv(K\cup L)$. Since $h_C=\max(h_K, h_L)$,
the positive and negative parts of $y$ are
\[
y_+=h_C-h_L\quad {\rm and}\quad
y_-=h_C-h_K,
\]
 respectively. Thus $|y|\in\HH$.

In order to prove $\QQ(|y|,|y|)=\QQ(y, y)$, it suffices to prove $\QQ(y_+,y_-)=0$, which is a consequence of the convex hull
formula for mixed volume established in~\cite{Gusev,Tropical,Hull}.
\end{proof}

 We conclude this section with the next theorem, which provides a form of the polytopal classification and follows from Theorem 13.1, Definition 9.5 and the
proof of Lemma 9.9(a) in~\cite{SVH}.
\begin{theorem}[{\cite[Theorem 13.1]{SVH}}]\label{pre:poly}
Let $\mathcal P=(P_1,\ldots,P_{n-2})$ be a critical collection of polytopes
in $\R^n$, with maximal critical sets $J_1,\ldots,J_s$ (possibly none). For each $i$ put
$\mu_i=\SSS^{\FormL_{J_i}}_{\mathcal P_{J_i}}$. If $w\in\HH$ and
$\SSS_{w,\mathcal P}=0$,
then there exist $x\in\R^n$ and differences of support functions
$\varphi_i$ on $\mathcal{L}_{J_i}$ satisfying the following conditions
\begin{enumerate}
\item $w=\ell_x+\sum_{i=1}^s\varphi_i\circ\FormP_{\mathcal{L}_{J_i}}$ on $\supp \SSS_{B,\mathcal P}$, and
\item for each $i\in [s]$,
\[
\int_{\FormS(\mathcal{L}_{J_i})}\varphi_i\,d\mu_i=0.
\]
\end{enumerate}
\end{theorem}

\section{\normalfont\bfseries Critical Subspaces and Estimates for Mixed Volume Forms}\label{sec:lemmas}
Throughout this section let $n\ge3$ and let $\CC=(C_1,\ldots,C_{n-2})$
be a critical collection with maximal critical sets $J_1,\ldots,J_s$.
This includes the supercritical case $s=0$. By translation invariance we
may assume that each $C_j$ contains the origin in its relative interior.

\subsection{Mixed fiber bodies and simultaneous replacement of critical measures}

For the sake of clarity, we set up the following notation. For each $i\in [s]$,  let
\begin{itemize}
\item $d_i=|J_i|+1$, the dimension of $\mathcal{L}_{J_i}$;
\item $A_i=B\cap \mathcal{L}_{J_i}$, the unit ball in $\mathcal{L}_{J_i}$;
\item $T_i=\mathcal{L}_{J_i}^\perp$, the orthogonal complement of $\mathcal{L}_{J_i}$;
\item $k_i=n-d_i$, the dimension of $T_i$;
\item $\mathcal R_i=\CC_{[n-2]\setminus J_i}$, the complement collection of $\CC_{J_i}$;
\item $\mu_i=\SSS^{\mathcal{L}_{J_i}}_{\CC_{J_i}}$, the mixed area measure of $\CC_{J_i}$ defined in $\mathcal{L}_{J_i}$.
\end{itemize}
Moreover, for each $i\in[s]$ and each convex body $X$, define
\[p_i(X)=\FormV_{T_i}(\FormP_{T_i}X,\FormP_{T_i}\mathcal R_i).\]
Note that when $k_i=1$, the functional $p_i(X)$ is precisely the projection width of $X$ onto $T_i$.  In view of the multilinearity of mixed volume together with  the fact $h_{\FormP_{T_i}X}= \left. h_X\right|_{T_i}$,
  we extend $p_i$ naturally to differences of
support functions.

\begin{lemma}\label{f:span}
The following assertions hold.
\begin{enumerate}
\item The support of $m:=\SSS_{B,\CC}$ spans $\R^n$.
\item  Each $\mu_i$ has its centroid at the origin, and its support  spans $\mathcal{L}_{J_i}$.
\item  $p_i(B)>0$ for each $i\in [s]$.
\end{enumerate}
\end{lemma}
\begin{proof}
For $v\ne 0$, the collection $([-v, v], B, C_1, \ldots, C_{n-2})$ is subcritical. This, together with  Lemma~\ref{pre:rank} implies that $n\FormV_n([-v, v],B,\CC)>0$. In other words,
\[
 \int_{\mathbb{S}^{n-1}} |\langle v, u\rangle|\,dm(u)>0.
\]
Thus $\supp m$ spans $\R^n$. Likewise, for $0\ne v\in E_i$, criticality
gives the dimension conditions of Lemma~\ref{pre:rank} for
$([-v,v],\CC_{J_i})$ in $E_i$. Hence
\[
 \int_{\FormS(E_i)}|\langle v,z\rangle|\,d\mu_i(z)
 =d_i\FormV_{E_i}([-v,v],\CC_{J_i})>0.
\]
Thus $\supp\mu_i$ spans $E_i$, and its first moment vanishes by translation invariance.

To see fact (3), observe that for $J\cap J_i=\varnothing$,
\[
 \dim \FormP_{T_i}\FormL_J=\dim \FormL_{J\cup J_i}-d_i\ge |J|.
\]
And thus, the collection $(\FormP_{T_i} B,\FormP_{T_i}\mathcal R_i)$ is subcritical in the space  $T_i$.  This, together with  Lemma~\ref{pre:rank} implies that  $p_i(B)>0$.
\end{proof}

We use the mixed fiber body formula of Esterov and Khovanskii~\cite[Theorem~7]{EK}
(see also~\cite{Esterov}). Fix $i\in[s]$ and suppress the subscript $i$ in
$E_i,T_i,d_i,k_i,\mu_i$ and $p_i$. Write $\mathcal D=(D_1,\ldots,D_{d-1})=\CC_{J_i}$.
For a convex body $Z$ and $y\in\FormP_T Z$, define
\[Z_y=\{x\in
E:x+y\in Z\},\]
and then, with respect to Lebesgue measure on $T$, define
\[
 \III_z(Z)=\int_{\FormP_T Z}h_{Z_y}(z)\,dy,\quad {\rm for}\  z\in E.
\]
Some basic facts are observed as follows. The integrand is bounded and upper semicontinuous on
$\FormP_T Z\times\FormS(E)$, since any limit of maximizing points
along a convergent sequence belongs to the limiting fiber.
It follows that $\III_z(Z)$ is finite and sublinear in $z$ and therefore the support function of a convex body in $E$.
Moreover,   if $\dim (\FormP_T Z)< k$, then $\III_z(Z)=0$.

\begin{lemma}\label{f:fiber}
Let $q=k+1$. Then there holds the following
\begin{enumerate}
\item The polarization $\HHH$ of $\III_z$ with respect to the convex body,
such that $\HHH(Z,\ldots, Z; z)=\III_z(Z)$ for each convex body $Z$, is symmetric and Minkowski multilinear.
\item For differences of support functions $Z_1,\ldots, Z_q$ in $\R^n$,
the function $z \mapsto \HHH(Z_1,\ldots, Z_q; z)$
is a difference of support functions on $E$ and
\begin{equation}\label{f:polar}
 \FormV_n(Z_1,\ldots, Z_q,\mathcal D)
 =\frac{(d-1)!\,q!}{n!}\int_{\FormS(E)} \HHH(Z_1,\ldots, Z_q; z)\,d\mu(z).
\end{equation}
\item If $h$ is a difference of support functions on $E$ and  $X$ is a difference of
support functions on $\R^n$, then
\begin{equation}\label{f:product}
 \QQ(h\circ \FormP_E,X)
 =\frac{(d-1)!\,k!}{n!}\,p(X)\int_{\FormS(E)}h\,d\mu.
\end{equation}
\end{enumerate}
\end{lemma}

\begin{proof}
Fix $z\in E$ and convex bodies $Z_1,\ldots,Z_m$. For each $j$, choose
$a_j>\max_{x\in Z_j}|\langle
x, z\rangle|$, and  in the space $T\oplus\R$ consider the convex body
\[
 U_j=\left\{(y, t): y\in \FormP_TZ_j,\ 0\le t\le a_j+h_{(Z_j)_y}(z)\right\}.
\]
For $s_j\ge 0$, let $Z(s)=\sum_j s_j Z_j$. The vertical section of $\sum_j
s_jU_j$ at $y\in \FormP_TZ(s)$ is an interval with lower endpoint zero. Meanwhile,  taking
the maximum over all decompositions $y=\sum_j s_j y_j$, with $y_j\in \FormP_TZ_j$, we
obtain its upper endpoint $\sum_j s_ja_j+h_{Z(s)_y}(z)$. Therefore,
\[
 \III_z(Z(s))=\vol_{q}\Big(\sum_j s_jU_j\Big)
 -\Big(\sum_j s_j a_j\Big)\vol_{k}(\FormP_TZ(s)).
\]
By Minkowski's formula, $\III_z(Z(s))$ is a homogeneous polynomial of degree $q$.
For $m=q$, define $q!\HHH(Z_1,\ldots,Z_q;z)$ to be the coefficient of
$s_1\cdots s_q$, using separate variables even when some bodies coincide.
Equivalently,
\[
 \HHH(Z_1, \ldots, Z_q; z) :=\frac1{q!}\sum_{J\subseteq [q]}
 (-1)^{q-|J|} \III_z\Big(\sum_{j\in J}Z_j\Big),
\]
where the empty sum is $\{0\}$. The coefficient is symmetric in the bodies.
Replacing one body by a Minkowski sum amounts to identifying two variables
in the polynomial for the enlarged collection. The terms linear in the
identified variable give additivity in that argument. Positive homogeneity
follows by scaling the corresponding variable. Taking all bodies equal gives
$\HHH(Z,\ldots,Z;z)=\III_z(Z)$.
Each map $z\mapsto\III_z(\sum_{j\in J}Z_j)$ is a support function on $E$.
Grouping the positive and negative terms shows that the polarization is
a difference of support functions on $E$. By multilinearity,
$\HHH$ extends to differences of support functions in each argument and
retains this property.

For $t_j\ge0$ put $D(t)=\sum_{j=1}^{d-1}t_jD_j\subseteq E$.
Then $\FormP_T(Z+D(t))=\FormP_T Z$ and
$(Z+D(t))_y=Z_y+D(t)$ for every $y\in\FormP_T Z$. Hence
\[
 \vol_n(Z+D(t))=\int_{\FormP_T Z}\vol_d(Z_y+D(t))\,dy.
\]
Comparing the coefficients of $t_1\cdots t_{d-1}$ and applying the
mixed volume integral formula in $E$ and Fubini's theorem, we obtain
\[
 \frac{n!}{q!}\FormV_n(Z[q],\mathcal D)
 =d!\int_{\FormP_T Z}\FormV_E(Z_y,\mathcal D)\,dy
 =(d-1)!\int_{\FormS(E)} \III_z(Z)\,d\mu(z).
\]
Here $Z[q]$ denotes $q$ copies of $Z$. Polarization in $Z$ gives
\eqref{f:polar}, first for convex bodies and then by multilinearity for
differences of support functions.

Finally, to obtain~\eqref{f:product}, apply
Lemma~\ref{pre:rank} to the $d$ arguments in $E$ and use the mixed
area formula there.
\end{proof}

Write $\HHH_i$ for the polarization above. Using the original tuple,
we define, for $f\in\HH$,
\begin{equation}\label{f:correction}
 \varphi_i(z)=\frac{k_i+1}{p_i(B)}\HHH_i(f,B,\mathcal R_i; z),
 \quad F_i=\varphi_i\circ \FormP_{E_i}\quad {\rm and}\quad
 g=f-\sum_{i=1}^s F_i .
\end{equation}

A finite nonnegative Borel measure $\rho_i$ on $\FormS(E_i)$ is
\emph{admissible} if it has centroid at the origin and its support spans $E_i$.
By Minkowski's existence theorem~\cite[Chapter~8]{Schneider}, it is
the surface area measure of a convex body with interior in $E_i$,
a polytope when the support is finite.

Next, we  replace each $\CC_{J_i}$ by an admissible measure  $\rho_i$ on $\FormS(E_i)$. For this aim, substitute $d_i-1$ copies of
this body for the members of $\CC_{J_i}$. Then, according to~\eqref{f:polar}, the
resulting form is linear in $\rho_i$ and agrees with the original
form when $\rho_i=\mu_i$. Each subfamily spans at least its original
direction space, and the span of each $J_i$ is unchanged. Thus the
maximal critical sets are preserved. Throughout these replacements, the functions in~\eqref{f:correction}
remain fixed.

\begin{lemma}\label{f:replace}
Let $f\in\HH$ and define $\varphi_i,F_i$ and $g$ by~\eqref{f:correction}.
\begin{enumerate}
\item If $\QQ(f,B)=0$, then $\int_{\mathbb{S}(E_i)}\varphi_i\,d\mu_i=0$ and $F_i\in\ker \QQ$ for every
$i$.
\item  If $f\in\ker \QQ$, then the function $g$ given in~\eqref{f:correction} belongs to
the kernel of every form obtained by replacing any number of maximal
critical sets by admissible measures supported on the respective
$\supp \mu_i$.
\end{enumerate}
\end{lemma}
\begin{proof}
Let $\QQ_\rho$ be the form obtained by replacing only $\CC_{J_i}$ by $\rho$.
Comparing the constants in~\eqref{f:polar} and~\eqref{f:product}, we obtain
\[
 \QQ_\rho(F_i,B)=\frac{(d_i-1)!\,k_i!}{n!}\,p_i(B)\int_{\mathbb{S}(E_i)}\varphi_i\,d\rho
 =\QQ_\rho(f,B)
\]
for every admissible $\rho$. When $\QQ(f,B)=0$, taking $\rho=\mu_i$
immediately yields the zero mean condition. And definition ~\eqref{f:product}
implies that $F_i\in\ker \QQ$. The first assertion is proved.

To prove the second assertion, suppose that $f\in\ker \QQ$. Clearly,  $g\in\ker \QQ$. We first treat admissible
replacements $\lambda_i\le c_i\mu_i$ with $c_i<\infty$. For this aim, choose sufficiently small $t_i>0$
to ensure that $\nu_i=\mu_i-t_i\lambda_i\ge\mu_i/2$. Then $\nu_i$ is
also admissible and dominated by $\mu_i$. In what follows, $\QQ_\rho$,
$\mathcal R_i$ and $p_i$ are computed with the current choices outside
$J_i$, while $F_i$ and $g$ remain fixed. By linearity,
\[\QQ_{\mu_i}=t_i \QQ_{\lambda_i}+\QQ_{\nu_i}.\]

For a single replacement, $\QQ_\rho(g, B)=0$ for $\rho=\lambda_i,\nu_i$.
To see this, observe that $F_i$ cancels the contribution of $f$, and by~\eqref{f:product}, all other terms
vanish since their intrinsic measures are unchanged.
The dimension criterion gives $\QQ_\rho(B,B)>0$, so Lemma~\ref{pre:kernel} yields $\QQ_\rho(g,g)\le0$.
The positive linear combination of these two values equals $\QQ(g, g)=0$.
Thus, from Lemma~\ref{pre:kernel} it follows that $g\in\ker \QQ_\rho$.

We have established the base case for a single replacement. We now proceed by induction on the number of dominated replacements. Choose two
distinct replaced sets $J_i$ and $J_j$,  keeping the other replacements fixed. Denote by $\QQ'$ the bilinear form associated with either of the measures $\lambda_i, \nu_i$ in $J_i$  and the
chosen replacement in $J_j$. By the induction hypothesis, restoring $\CC_{J_i}$ makes the pairing
of $g$ with $A_i$ vanish. Since $h_{A_i}=1$ on
$\FormS(E_i)$ and $\mu_i$ has positive mass, it follows from \eqref{f:product} that
$p_i(g)=0$. Crucially, this factor is independent of the specific choice in $J_i$,  which implies
$\QQ'(g, A_i)=0$. Restoring $\CC_{J_j}$ instead gives $\QQ'(g,A_j)=0$
by an identical argument, given the symmetry between $J_i$ and $J_j$.

We claim that $\QQ'(A_i,A_j)>0$. For any reference set $J$, adjoining $A_i$
yields a dimension of at least $\dim \FormL_{J\cup J_i}\ge |J|+1$, as computed in the original tuple. The same holds for $A_j$. Adjoining both $A_i$ and $A_j$ gives
dimension at least $\dim \FormL_{J\cup J_i\cup J_j}\ge |J|+2$; this is because the union
strictly contains the maximal critical set $J_i$ and, by its maximality, cannot itself be critical.
Lemma~\ref{pre:rank} then establishes the claim. Consequently, $A_i+A_j$ is a positive
direction orthogonal to $g$ for both quadratic forms. By linearity and induction,
\[
 t_i \QQ_{\lambda_i}(g, g)+\QQ_{\nu_i}(g,g)=\QQ_{\mu_i}(g,g)=0.
\]
Since both terms on the left-hand side are nonpositive, each must vanish individually. Finally, by Lemma~\ref{pre:kernel}, $g$
belongs to both kernels.

To remove the domination assumption, suppose that a continuous function $h$ on
$\FormS(E_i)$ has integral zero against every admissible measure dominated by a
multiple of $\mu_i$. Let $\ell$ be its orthogonal projection onto the linear functions in
$\LLL^2(\mu_i)$ and set $e=h-\ell$. Since
\[\int ze(z)\,d\mu_i(z)=0,\]
both $\mu_i$ and $(1+\varepsilon e)\mu_i$ are admissible and dominated
by $2\mu_i$ for sufficiently small $\varepsilon>0$. Subtracting the
two integral identities and using orthogonality,
we obtain
\[\int e^2\,d\mu_i=\int he\,d\mu_i=0.\] Thus $h=\ell$ on $\supp \mu_i$
by continuity. Consequently, its integral vanishes against every centered measure
supported there.

Fix the choices outside $J_i$. By~\eqref{f:polar}, the pairing of $g$
with each convex body $X$ is a constant times the integral of the
continuous function $\HHH_i(g,X,\mathcal R_i;\cdot)$ against the measure
in $J_i$. Apply the preceding result to this function, initially maintaining the domination assumption for the other choices. By iterating this process and treating the previously fixed measures as arbitrary, we remove the domination assumption in every position.
\end{proof}

The following observation allows us to apply~\eqref{f:polar} to products.

\begin{lemma}\label{f:products}
On the unit sphere the product of two differences of support functions
is again a difference of support functions.
\end{lemma}
\begin{proof}
For $0\in U\subseteq RB$, let
\[
 W_R(U)=\conv\bigcup_{0\le t\le R}
 \big(2tU+(R^2-t^2)B\big).
\]
The union is compact and a continuous image of $[0,R]\times U\times B$. For each
unit vector $u$, $2th_U(u)-t^2$ attains its maximum on $[0,R]$ at $t=h_U(u)$.
And thus, $h_U^2=h_{W_R(U)}-h_{R^2B}$ on the sphere.
Given $y=h_U-h_V$, we may add the same ball to $U$ and $V$, ensuring that
both contain zero. Then the desired result follows from the identities
\[
 y^2=2h_U^2+2h_V^2-h_{U+V}^2\quad {\rm and}\quad
 2yw=(y+w)^2-y^2-w^2.
\]
When applied to a mixed volume, the spherical product is
extended by positive homogeneity of degree one.
\end{proof}

\subsection{A uniform estimate for polytopal approximations of the free bodies}\label{u:tests}

Assume $n\ge3$ and that the reference bodies in the maximal critical
subfamilies are polytopes. We first introduce finitely many tests to
detect the contributions of the critical subspaces. By Lemma~\ref{f:span},
$U_i=\supp\mu_i$ is a finite spanning set in $E_i$. Choose a basis
$\lambda_{i,a}$ of
\[
 \left\{(b_u)_{u\in U_i}:\ \sum_{u\in U_i}b_u u=0\right\},
\]
which consists of strictly positive vectors. Indeed, these vectors form a
relatively open set which  contains the weights of $\mu_i$. Regard each
$\lambda_{i,a}$ as a measure and choose $c_{i,a}>0$ so that
$\nu_{i,a}=\mu_i-c_{i,a}\lambda_{i,a}$ is strictly positive on $U_i$.
Both measures are centered. By Minkowski's existence theorem they are
surface area measures of full-dimensional polytopes in $E_i$.
Denote by $\QQ_{i, a}$ and $\widehat \QQ_{i, a}$ the forms obtained by
replacing $\CC_{J_i}$ by $\lambda_{i, a}$ and $\nu_{i, a}$, respectively. From~\eqref{f:polar} it follows that
\begin{equation}\label{u:split}
 \QQ=c_{i, a} \QQ_{i,a}+\widehat{\QQ}_{i, a}.
\end{equation}
These replacements preserve the maximal critical sets. Translate the
new polytopes so that zero lies in their relative interiors.

Let $\QQ_b$ range over $\QQ$ and all these auxiliary forms. When $s=0$, only $\QQ$ occurs. For a convex body
$M$, denote the measures representing $n \QQ_b(\cdot,M)$ and $n \QQ(\cdot,M)$
by $m_b^M$ and $m^M$. By~\eqref{u:split} and density of $\HH$,
$0\le c_bm_b^M\le m^M$, where $c_b=c_{i,a}$ for $\QQ_{i,a}$ and
$c_b=1$ otherwise. These constants are independent of $M$ and the free
bodies. For $y\in\HH$ set
\begin{equation}\label{u:def}
 D_{\QQ}(y)=\max_b |\QQ_b(y,B)|+\sqrt{[-\QQ(y,y)]_+},
 \qquad T_\QQ(y)=\sup_{M\subseteq B} \QQ(|y|,M),
\end{equation}
where the tests are fixed and $M$ ranges over convex bodies.
The integral formula for $\QQ$ shows that $T_\QQ$ is a seminorm.

First fix a polytopal tuple $\CC$. Following Shenfeld and van
Handel~\cite[Lemmas 5.1 and 5.3--5.5]{SVH} (see also~\cite[Section 5.2]{Duke}),
choose a simple polytope $H$ with zero in its interior whose normal fan
refines those of the $C_i$. Their construction applies; this is because for large
$t$, $t h_H-\sum_i h_{C_i}$ is strictly convex across every wall and
thus the support function of a polytope with the same fan as $H$.
Each two-dimensional cone cuts out a great circle arc $e$ of length
$0<L_e<\pi$. For $u$ in the relative interior of $e$, the faces
$F(C_i, u)$ are constant and may be translated into
$E_e=(\operatorname{span}e)^\perp$. Let
\[
 \gamma_e=\frac{1}{n-1}\FormV_{E_e}(F(C_1,u),\ldots, F(C_{n-2},u)).
\]
Then $m$ is length measure with density $\gamma_e$ on each arc,
and $\Gamma$ is the union of the closed arcs with $\gamma_e>0$.
Each arc is counted once.

\begin{lemma}\label{u:energy}
For differences $v, w$ of polytopal support functions, we have
\[
 n\QQ(v, w)=\sum_{\gamma_e>0}\gamma_e
 \int_0^{L_e}(vw-v'w')\,dt,
\]
where differentiation is with respect to arc length.
\end{lemma}

\begin{proof}
Choose a simple polytope whose normal fan refines those of $H$ and the polytopes
defining $v, w$. For each unit ray generator $\xi$ of this refinement, we have
\[
 \SSS_{w,\CC}(\{\xi\})=\sum_{e\ni\xi}\gamma_e\,\partial_e w(\xi),
\]
where the sum and the weights refer to the refinement and the derivative is
taken into the arc. To see this, observe that for $w=h_K$, the mass at $\xi$ is
\[
 \FormV_{\xi^\perp}(F(K,\xi),F(C_1,\xi),\ldots,F(C_{n-2},\xi)),
\]
with the faces translated into $\xi^\perp$.

To apply the above area formula,
note that the projected star of the ray is the normal fan of the corresponding
facet of the refining polytope and refines the fans of the translated faces. In
the direction of the unit tangent $\tau$ into
$e$, the exposed subfaces of the reference faces are precisely those which
define $\gamma_e$, up to translation. Besides,
$h_{F(K,\xi)}(\tau)=\partial_e h_K(\xi)$ when the face is translated
parallel to $\xi$. Subtraction yields the desired formula.

On each refined arc,
\[w''+w=0.\]
 And thus, the integral $\int_e(vw-v'w')$ is the
sum of $v$ times the inward derivative of $w$ at the two endpoints.
Then, from the atomic
formula, summing with the weights $\gamma_e$ yields $n \QQ(v, w)$. Subdivision preserves the weight of an original arc. Any
other refined arc has weight zero; this is because its relative interior lies
in the relative interior of an original cone of dimension $k>2$ and
the reference faces are parallel to a common $(n-k)$-space.
\end{proof}

\begin{lemma}\label{u:fixed}
For the fixed polytopal tuple and every difference $y$ of polytopal
support functions there is $x\in\R^n$ such that
\[
 \|y-\ell_x\|_{\CCC(\Gamma)}+T_\QQ(y-\ell_x)\le C D_\QQ(y).
\]
The constant depends only on the tuple, the chosen graph and the auxiliary forms.
\end{lemma}

\begin{proof}
Denote by $X$ the class of  the continuous functions on $\Gamma$ which satisfy the equation
\[\psi''+\psi=0\] inside each arc of positive weight. The endpoint
values $a$ and $b$ determine
\[\psi(t)=\frac{(a\sin(L_e-t)+b\sin t)}{\sin L_e}.\]
Consequently, $X$ is finite dimensional. This interpolant on the arc is the restriction of
a linear function on the cone over the arc. By assigning arbitrary values
to the other ray generators and extending linearly on each simplicial
cone, we obtain a global extension. Adding a sufficiently large multiple of $h_H$ ensures that the resulting function is convex across every wall, so it is a difference of polytopal support
functions. By Lemma~\ref{u:energy}, the induced form on $X$ is independent
of these extensions. For a  polytopal difference $z$, let $Iz\in X$ denote the interpolant of the vertex values. Since the difference $z-Iz$ vanishes at the
endpoints, an integration by parts against $\psi\in X$ yields
\[\QQ(z-Iz,\psi)=0.\]

Let $h=h_H$. From the dimension criterion and monotonicity,  it follows that
\[ \QQ(B, B)>0\quad  {\rm and}\quad  \QQ(h, h)>0.\]
From the orthogonal estimate~\eqref{CS}
with positive direction $B$, we deduce that
\[ |\QQ(y, h)|\le CD_\QQ(y).\]
 And by subtracting the component along $h$, we arrive at the following
\[
 z=y-\frac{\QQ(y, h)}{\QQ(h, h)}h,\quad
 \QQ(z, h)=0 \quad {\rm and}\quad  0\le -\QQ(z,z)\le CD_\QQ(y)^2.
\]
Let $\psi=Iz$ and $r=z-\psi$. Since $h|_\Gamma\in X$, by interpolation we obtain
\[\QQ(\psi, h)=\QQ(r,\psi)=0.\]
And  thus,  $\QQ(\psi,\psi)\le 0$. Then, by expanding $r$
in a sine series on each arc, where its endpoint values vanish, we see that
$\int_e r^2\le (L_e/\pi)^2\int_e |r'|^2$. Hence,
\[
 -n \QQ(r, r)\ge\sum_{\gamma_e>0}
 \gamma_e(1-L_e^2/\pi^2)\int_0^{L_e}|r'|^2\,dt.
\]
All coefficients are positive. Since
\[\QQ(z, z)=\QQ(\psi,\psi)+\QQ(r, r)\quad {\rm and}\quad
\|r\|_{\CCC(e)}\le\sqrt{L_e}\,\|r'\|_{\LLL^2(e)},\]
 this implies
\[\|r\|_{\CCC(\Gamma)}+\sqrt{-\QQ(\psi,\psi)}\le CD_\QQ(y).\]
Denote by $N$ the kernel of $\QQ$ on $X$. From the Cauchy-Schwarz inequality, the null space of
$-\QQ$ on the $\QQ$-orthogonal complement of $h$ in $X$ is precisely $N$. From the
equivalence of norms on the quotient of this complement by $N$, there exists
$w\in N$ such that
\[\|\psi-w\|_{\CCC(\Gamma)}\le C\sqrt{-\QQ(\psi,\psi)}.\]
From this together with
the bounds for $r$ and $y-z$, it follows that
\[\|y-w\|_{\CCC(\Gamma)}\le CD_\QQ(y).\]

We characterize the common null space of the linear functionals $\QQ_b(\cdot,B)$ restricted to  $N$. Extend $w\in N$ using the construction described previously. For every polytopal difference $v$, the orthogonality property yields
$\QQ(w, v)=\QQ(w, Iv)=0$. Approximating each convex body by polytopes, we see that
$w\in\ker \QQ$. From this and Theorem~\ref{pre:poly}, it follows that  on $\Gamma$
\[
 w=\ell_x+\sum_i\varphi_i\circ\FormP_{E_i}
 \quad {\rm and}\quad  \int\varphi_i\,d\mu_i=0,
\]
where each $\varphi_i$ is a difference of support functions on $E_i$.

Since $c_b m_b^B\le m$, this implies that each $m_b^B$ is supported on $\Gamma$, and
\[
 |\QQ_b(w-y,B)|\le n^{-1}m_b^B(\FormS^{n-1})\|w-y\|_{\CCC(\Gamma)}.
\]
Consequently, the representation on $\Gamma$ suffices to evaluate every test.
Suppose they all vanish on $w$. Replacing the $i$th subfamily leaves the
other intrinsic measures unchanged. So, from~\eqref{f:product}  we obtain
\[
 0=\QQ_{i,a}(w, B)
 =\frac{(d_i-1)!\,k_i!}{n!}\,p_i(B)\int\varphi_i\,d\lambda_{i, a}.
\]
By Lemma~\ref{f:span}, the vector of values of
$\varphi_i$ on $U_i$ is orthogonal to the kernel of the matrix with
columns $u\in U_i$. So, there exists $x_i\in E_i$ such that
\[\varphi_i=\ell_{x_i}\quad {\rm on}\ U_i.\]
 By Lemma~\ref{pre:abs}, $|\varphi_i-\ell_{x_i}|$ is a
difference of support functions on $E_i$. Then, from~\eqref{f:product}
it follows that
\[\int|\varphi_i\circ\FormP_{E_i}-\ell_{x_i}|\,dm=0.\]
By continuity, we conclude that $\varphi_i\circ\FormP_{E_i}=\ell_{x_i}$
on $\Gamma$. Consequently, the common kernel in $N$ is exactly the space
$\operatorname{Lin}(\Gamma)$ of linear restrictions; the reverse inclusion is a direct consequence of translation invariance. In particular, in the absence of critical sets, the polytopal classification yields $N=\operatorname{Lin}(\Gamma)$ directly.

The maximum of the absolute values of the tests is therefore a norm on
$N/\operatorname{Lin}(\Gamma)$. From the equivalence of norms and the bound
for $\|w-y\|_{\CCC(\Gamma)}$ obtained above, it follows that
\[
 \operatorname{dist}_{\CCC(\Gamma)}(w,\operatorname{Lin}(\Gamma))
 \le C\max_b |\QQ_b(w,B)|\le C D_{\QQ}(y).
\]
Choose a point $x$ which attains this distance. By the triangle inequality, the choice yields the
supremum norm estimate. The same $x$ suffices for operator $T_\QQ$, since for
$M\subseteq B$ the measure $\SSS_{M,\CC}$ is supported on $\Gamma$ and
has mass $n\QQ(B,M)\le n\QQ(B,B)$, which ensures the required bound.
\end{proof}

The constant in Lemma~\ref{u:fixed} depends on the arc lengths and
weights of a fixed graph. To approximate the free bodies, it suffices to establish the $T_\QQ$-estimate with a constant that is independent of the approximating fans. Without loss of generality, we fix an ordering of the free indices.
For each such $i$, we select a simplex $\Delta_i\subseteq C_i$ that shares the same linear span as $C_i$ and satisfies $0\in\operatorname{relint}\Delta_i$, ensuring the non-degeneracy of the approximation.

\begin{lemma}\label{u:bound}
For any  convex bodies $K, L$, there exist polytopes $K_j\to K$, $L_j\to L$
and, for each free index $i$, there exist polytopes $P_{i, j}\supseteq C_i$ converging to $C_i$ in the Hausdorff metric, satisfying the following property. For each $j$ there
is a simplicial normal fan that refines those of these polytopes, as well as those of the simplices $\Delta_i$ and the fixed critical polytopes and their auxiliary replacements. Starting with the bodies $P_{i, j}$ in each free position, one successively replaces them with the simplices $\Delta_i$ according to the
chosen order. At every stage of this process, including the initial one, the current form
$\QQ$ satisfies
\[
 \inf_{x\in\R^n} T_\QQ(y-\ell_x)\le C D_\QQ(y)
\]
for every continuous function  $y$ that is linear on each cone of the common fan.
The constant $C$ depends only on the dimension $n$, the fixed critical polytopes, the
test functions, the inscribed simplices and a common outer radius for the
reference bodies. In particular, it is independent of $j$, $K,L$ and
the varying fan.
\end{lemma}

\begin{proof}
We choose polytopal approximations $K_j, L_j$ and outer approximations
$P'_{i, j}$ of the free bodies. By~\cite[Lemma 5.1]{SVH}, we can select a simple
polytope $Z_j\subseteq B$ with $0\in\operatorname{int}Z_j$
whose normal fan refines the normal fans of  these approximations as well as those of  all the fixed polytopes mentioned above. We then define
\[P_{i, j}=P'_{i, j}+j^{-1}Z_j.\]
 By the common refinement rule for
Minkowski sums~\cite[proof of Lemma~5.1]{SVH}, the normal fan of each $P_{i, j}$ coincides
exactly with that of $Z_j$, and $0\in\operatorname{int}P_{i, j}$.
Following argument in Lemma~\ref{u:fixed}, we observe that every continuous function that is linear on each
cone can be expressed as the difference of support functions of polytopes, where these support
functions are themselves  linear on the respective cones.

The proof proceeds by backward induction.  At the final stage, we fix, once and for
all, a graph structure associated with  the critical polytopes and the inscribed simplices.
Lemma~\ref{u:fixed} applied to this graph holds for every polytopal difference,
regardless of its fan. This is the only stage at which Lemma~\ref{u:fixed} is invoked.

For the induction step, we suppress the index $j$ to simplify notation, setting $P=P_{i, j}$ and $A=\Delta_i$, and  let $\mathcal R_b$ denote the remaining tuples. The forms before
and after replacement are
\[
 \QQ_b(s, t)=\FormV_n(s, t, P, \mathcal R_b),\quad
 q_b(s, t)=\FormV_n(s, t, A, \mathcal R_b).
\]
Omitting the subscript $b$ indicates the original choice of the critical bodies, distinguishing it from the replaced version.

\bigbreak

\smallskip
\noindent\emph{Bounds independent of the fan.}
At every stage, each subfamily spans at least its original direction space. Indeed, since $P_{i, j}\supseteq C_i$ and $\Delta_i$ spans the direction
space of $C_i$, and since an auxiliary replacement ensures that each member of
$J_\ell$ spans the full space $E_\ell$, no new critical sets
arise due to the preservation of dimension; consequently, the original maximal ones remain critical.

Let $R\ge 1$ be chosen such that $RB$ contains all reference bodies at all
stages, including those arising from auxiliary replacements. We claim that the following
quantities admit a common lower bound $c>0$ independent of $j$, $K,L$
and the fan:
\[
 \QQ_b(B,B),\quad \QQ(P,P),\quad \QQ(A,A),\quad q_b(P,P).
\]
Indeed, by monotonicity it suffices to replace each free approximating polytope
with its fixed simplex. In the last three mixed volumes, the simplex $\Delta_i$ occurs three times.  Consider a subfamily containing $k\in\{1,2,3\}$ copies along with other
indices $J$.  Since $i$ is a free index, the dimension of this subfamily satisfies
\[
 \dim \FormL_{J\cup\{i\}}\ge |J|+3\ge |J|+k.
\]
 All remaining dimension conditions follow
from the standing
rank condition or the presence of a ball. Therefore, Lemma~\ref{pre:rank}
guarantees the positivity of finitely many fixed mixed volumes. Their minimum serves as the constant $c$. Finally, monotonicity provides uniform upper bounds for the mixed volumes of bodies contained in $RB$.

Let  $\delta=D_\QQ(y)$. By Lemma~\ref{pre:kernel}, we obtain
\[\QQ_b(y, y)\le \frac{\QQ_b(y, B)^2}{\QQ_b(B, B)}\le C\delta^2.\]
 Since
$\QQ(y, y)\ge -\delta^2$, applying this upper bound to either auxiliary term
in~\eqref{u:split} bounds the other from below. The coefficients are
fixed, so $|\QQ_b(y,y)|\le C\delta^2$ for every $b$. From~\eqref{CS} it follows that
\[
 |\QQ_b(y,M)|\le C\delta \quad{\rm for}\  M\subseteq RB.
\]
We now remove the component of $y$ in the direction $h_P$. Let
\[
 a=\frac{\QQ(y,P)}{\QQ(P,P)},\quad Y=y-ah_P \quad {\rm and}\quad  r=-\QQ(Y,Y).
\]
Then, $\QQ(Y,P)=0$, $|a|\le C\delta$ and,
\[0\le r= -\QQ(y,y)+a^2 \QQ(P,P)\le C\delta^2.\]

\bigbreak
\smallskip
\noindent\emph{A variational argument on the facets.}
We next construct a function $u$ on the same fan in order to estimate both
$D_q(u)$ and $T_\QQ(Y-u)$. For each unit ray generator $\xi$, let
\[h_\xi=h_P(\xi),\quad
 m_\xi(s,t)=\FormV_{\xi^\perp}(s^\xi,t^\xi,\mathcal R^\xi)\quad {\rm and}\quad
 \omega_\xi=m_\xi(P,P).
\]
Here $K^\xi=F(K,\xi)$ is translated into $\xi^\perp$. By bilinearity, we can extend
$m_\xi$  to differences of support functions on the fan.
Since $P$ has precisely the common fan, this implies that $P^\xi$ is a facet. It contains a
translate of a sufficiently small copy of any given face in $\xi^\perp$.
Thus, if $\omega_\xi=0$, by monotonicity and bilinearity we deduce that $m_\xi=0$.

To facilitate the analysis, we introduce a scalar product on the coordinates where $\omega_\xi>0$, defined as follows:
\[
 \langle s,t\rangle_*=\frac1n\sum_{\omega_\xi>0}
 \frac{\omega_\xi}{h_\xi}s(\xi)t(\xi).
\]
On a simplicial fan, ray values extend linearly on each cone. The atomic formula implies that
\[
 \QQ(s, t)=\frac1n\sum_\xi s(\xi)m_\xi(t,P),\quad
 \QQ(s,P)=\langle s, h_P\rangle_* \quad {\rm and}\quad
 \|h_P\|_*^2=\QQ(P,P).
\]
By symmetry, $\QQ$ is independent of the zero-weight coordinates in both arguments.
For the purpose of minimization, we restrict our attention to these positive-weight coordinates.

Under the constraint $\QQ(v,P)=0$ the energy functional simplifies to $\mathcal E(v)=-\QQ(v, v)\ge 0$. Consequently, the functional
$\mathcal E(v)+\|Y-v\|_*^2$ is strictly convex and coercive on this subspace.
Let $u$ be its unique minimizer. Fix an arbitrary extension of $u$ to the remaining rays
and apply this extension consistently across all forms. Setting$z=Y-u$, the first variation condition yields
\[
 \QQ(u,t)=-\langle z,t\rangle_*
\]
for all $t$ orthogonal to $h_P$ in the indicated scalar product. This holds
for all $t$, since both sides vanish at $h_P$. Testing first with $z$
and then with each positive-weight coordinate vector yields
\[
 r=\mathcal E(u)+2\|z\|_*^2+\mathcal E(z)\quad{\rm and}\quad
 m_\xi(u,P)=-\omega_\xi z(\xi)/h_\xi.
\]
Note that $\mathcal E(u),\mathcal E(z)\ge 0$, since both functions are
$\QQ$-orthogonal to $P$. The second identity extends to zero-weight rays,
since $m_\xi$ vanishes identically in that case.
For $\omega_\xi>0$, applying Lemma~\ref{pre:kernel} in $\xi^\perp$
with positive direction $P^\xi$ leads to the estimate
\[
 m_\xi(u,u)\le \frac{m_\xi(u,P)^2}{\omega_\xi}
 =\omega_\xi z(\xi)^2/h_\xi^2.
\]
Multiplying by the non-negative factor $(h_P-h_A)(\xi)\in[0,h_\xi]$ and summing over $\xi$, we obtain, by symmetry and the atomic formula for $\SSS_{u, u,\mathcal R}$, the following
\[
 \QQ(u,u)-q(u,u)
 =\frac1n\sum_\xi (h_P-h_A)(\xi)m_\xi(u,u)\le\|z\|_*^2.
\]
In particular, this implies
\[q(u,u)\ge-\mathcal E(u)-\|z\|_*^2\ge-r.\]

Although $|z|$ need not be linear on the cones, only its ray values
enter the integral against $\SSS_{P,P,\mathcal R}$. Thus
\[
 \QQ(|z|,P)=\frac1n\sum_\xi\omega_\xi|z(\xi)|
 \le\sqrt{\QQ(P,P)}\,\|z\|_*.
\]
By Lemma~\ref{pre:abs}, $\QQ(|z|,|z|)=\QQ(z, z)\ge-r$. Applying~\eqref{CS}
to $|z|$ and $M\subseteq B$ with positive direction $P$, and using that
$\QQ(P,P)\ge c$ and the uniform upper bound for $\QQ(P,M)$, we obtain
\[
 T_\QQ(z)\le C\sqrt r\le C\delta.
\]
In particular, this estimate requires no uniform lower bound for the individual
positive $\omega_\xi$.

\bigbreak
\smallskip
\noindent\emph{Passage between the two tuples.}
To control the same extension in the auxiliary forms, we employ the inequalities
\[ c_bm_b^A\le m^A\quad {\rm and}\quad A/R\subseteq B.\]
 This leads to the estimate
\[
 |\QQ_b(z,A)|\le \QQ_b(|z|,A)\le c_b^{-1} \QQ(|z|,A)
 \le R c_b^{-1} T_\QQ(z).
\]
Since the constants $c_b$ remain fixed throughout the induction process, we obtain
\[
 |q_b(u,P)|=|\QQ_b(u,A)|
 \le |\QQ_b(y,A)|+|a| \QQ_b(P,A)+|\QQ_b(z,A)|\le C\delta.
\]
Given the lower bound $q_b(P,P)\ge c$, Lemma~\ref{pre:kernel} implies that
$q_b(u,u)\le C\delta^2$. Combining this with the bound $q(u,u)\ge-r\ge-C\delta^2$,  and using the splitting in~\eqref{u:split} for each auxiliary pair,  we derive the reverse estimate
$q_b(u,u)\ge-C\delta^2$. Finally, applying the Cauchy-Schwarz inequality~\eqref{CS} with positive direction $P$
we obtain $|q_b(u,B)|\le C\delta$, which implies $D_q(u)\le C\delta$.

By the induction hypothesis, for any $\varepsilon>0$ there exists $x$ such that
$T_q(u-\ell_x)\le C\delta+\varepsilon$. Interchanging $P$ and $A$, we obtain
\[
 \QQ(|u-\ell_x|,A)=q(|u-\ell_x|,P)\le R(C\delta+\varepsilon).
\]
Since $Y=u+z$ and $\QQ(|z|,A)\le RT_\QQ(z)$, by the integral formula we obtain
\[ \QQ(|Y-\ell_x|,A)\le C(\delta+\varepsilon).\] By Lemma~\ref{pre:abs}
and translation invariance,
\[
 \QQ(|Y-\ell_x|,|Y-\ell_x|)=\QQ(Y,Y)=-r.
\]
Applying~\eqref{CS} with positive direction $A$ and using $\QQ(A,A)\ge c$,
we see that
\[T_\QQ(Y-\ell_x)\le C(\delta+\varepsilon),\]
 and also,
$T_\QQ(ah_P)\le C|a|$, since $0\in P\subseteq RB$. The asserted infimum bound follows from subadditivity by letting
$\varepsilon\downarrow0$. Consequently, the fixed graph estimate yields the stated uniform constant at every stage, completing the induction in at most
$n-2$ steps.
\end{proof}

We now pass to the limit with the critical measures and tests fixed.

\begin{lemma}\label{u:limit}
Suppose the bodies in the maximal critical subfamilies are polytopes.
For arbitrary free bodies there is a constant $C$, depending only on
the tuple and the auxiliary forms, such that for every $g\in\HH$,
\[
 \min_{x\in\R^n}T_\QQ(g-\ell_x)\le C D_\QQ(g).
\]
In particular, if $g\in\ker \QQ$ and $g\in\ker \QQ_{i,a}$ for all $(i, a)$, then there is a unique vector $x\in\R^n$ for which $g=\ell_x$ throughout $\supp \SSS_{B,\CC}$.
\end{lemma}

\begin{proof}
Fix the inscribed simplices for the given tuple. Taking $P'_{i, j}\subseteq
C_i+B$ within the preceding proof, we may assume that the outer approximating
polytopes lie in $C_i+2B$. Then,  the common outer radius in Lemma~\ref{u:bound}
is independent of $g$. Represent $g=h_K-h_L$ for a pair $(K, L)$ of convex bodies, and denote the
approximating form and measure by $\QQ^{(j)}$ and $m_j$, respectively.

Applying
Lemma~\ref{u:bound} at the initial stage to $y_j=h_{K_j}-h_{L_j}$, we may choose
$x_j$ to ensure that
\[
 T_{\QQ^{(j)}}(y_j-\ell_{x_j})\le C D_{\QQ^{(j)}}(y_j)+j^{-1}.
\]
Since the auxiliary replacements are fixed, by continuity of mixed volumes we deduce that the finitely many pairings in~\eqref{u:def} converge.
Consequently, $D_{\QQ^{(j)}}(y_j)\to D_\QQ(g)$ and $m_j$ converges weakly to $m=\SSS_{B,\CC}$.
To see that the $x_j$ are bounded, take $B$ as a test body and let
\[G_j=\int
uu^{\mathsf T}\,dm_j(u).\] Then we have
\[
 \left|G_jx_j-\int u y_j(u)\,dm_j(u)\right|
 \le\int|y_j-\ell_{x_j}|\,dm_j
 \le nT_{\QQ^{(j)}}(y_j-\ell_{x_j}).
\]
The integrals of $u y_j$ are bounded since $y_j\to g$ uniformly and
the masses of $m_j$ are bounded. By Lemma~\ref{f:span}, the limit
$\int uu^{\mathsf T}\,dm(u)$ of $G_j$ is positive definite. Hence
the inverses of $G_j$ are uniformly bounded for large $j$, and so
is $(x_j)$.

By compactness, we may pass to a subsequence such that $x_j\to x$. For each fixed $M\subseteq B$,
the weak convergence of mixed area measure with first argument $M$
and the uniform convergence of $|y_j-\ell_{x_j}|$ together imply that
$\QQ(|g-\ell_x|,M)\le C D_\QQ(g)$. Taking the supremum yields the same
bound for $T_\QQ(g-\ell_x)$. Finally, the lower semicontinuity in $x$ combined with the same bound obtained by testing
with $B$, ensures attainment of the minimum.

Under the kernel assumptions, $D_{\QQ}(g)=0$ by definition and, for the auxiliary forms, by~\eqref{u:split}.
Testing with $B$ yields $\int|g-\ell_x|\,dm=0$. Thus $g=\ell_x$ on
$\supp m$ by continuity, and $x$ is unique by Lemma~\ref{f:span}.
\end{proof}

We can now settle the supercritical case stated in the introduction.
Here $s=0$, so there are no critical subfamilies or auxiliary forms.
Suppose $\QQ(K,L)>0$ and set $f=h_K-ah_L$, where $a=\QQ(K,B)/\QQ(L,B)$.
By Lemma~\ref{pre:kernel}, equality in~\eqref{AF} is equivalent to
$f\in\ker\QQ$. In this case Lemma~\ref{u:limit} gives $f=\ell_x$ on
$\Gamma=\supp\SSS_{B,\CC}$ for a unique $x\in\R^n$.
Conversely, if $f=\ell_x$ on $\Gamma$, then both $\ell_x$ and
$f-\ell_x$ belong to $\ker\QQ$ by translation invariance and the support
inclusion in Section~\ref{sec:pre}. This proves the assertion.
\subsection{A spectral estimate for replacing a reference body by the unit ball}\label{s:lemmas}

Assume the inclusion conditions stated in Theorem~\ref{s:stability} and further  suppose that
each support function $h_{C_i}$ is  of class $\CCC^\infty$ with $H_{h_{C_i}}>0$. Write $\CC=(P,\mathcal R)$, where $\mathcal
R=(R_1,\ldots,R_{n-3})$, and let
\[
 \FormF(f, g)=\frac{\FormV_n(f, g, P,\mathcal R)}{\kappa_n}\quad {\rm and}\quad
 \FormG(f, g)=\frac{\FormV_n(f, g, B,\mathcal R)}{\kappa_n}.
\]
Define $D_{\FormG}$ and $T_{\FormG}$ as for $\FormF$. Following
Shenfeld and van Handel~\cite[Sections~2--3]{Bochner},  let
\[
 \mathfrak d(f, g)=\det(H_f, H_g, H_{h_{R_1}},\ldots, H_{h_{R_{n-3}}}),\quad
 p=h_P \quad {\rm and}\quad \omega=\mathfrak d(p, p).
\]
Then $\omega>0$. On the sphere, consider
\[
 d\mu=\frac{\omega}{n\kappa_n p}\,d\sigma\quad{\rm and}\quad
 \mathcal A f=\frac{p\,\mathfrak d(f, p)}{\omega}.
\]
From the density formula for $\SSS_{g, P, \mathcal R}$, for $f\in\HH$ and smooth $g$ we have
\begin{equation}\label{s:integral}
 \FormF(f, g)=\langle f,\mathcal A g\rangle_{\LLL^2(\mu)}.
\end{equation}
In particular, $\mathcal A$ is
symmetric on smooth functions and $\mathcal A p=p$.

For each fixed tuple, $\mathcal A$ is uniformly elliptic. Indeed, if
$H_{h_{C_i}}\ge c\,\mathrm{id}$ for all $i$ and some $c>0$, then by
\cite[Lemma~4.8]{Duke} the mixed discriminant in the principal symbol,
up to sign, is bounded below by
\[
 c^{n-2}\det(\xi\otimes\xi,\mathrm{id},\ldots,\mathrm{id})
 =c^{n-2}|\xi|^2/(n-1).
\]
Since the factor $p/\omega$ and the density of $\mu$ are smooth and strictly
positive, the self-adjoint realization of $\mathcal A$ on $\LLL^2(\mu)$, defined on domain
${\mathrm H}^2(\FormS^{n-1})$, possesses a compact resolvent. By elliptic regularity, this operator admits an orthonormal basis consisting of smooth eigenfunctions. See
\cite[Section~3]{Bochner}, \cite[Section~4.4 and Proposition~4.14]{Duke}.

\begin{lemma}\label{s:split}
Suppose that $Y$ is smooth and $\langle Y, p \rangle_{\LLL^2(\mu)}=0$, and let
$r=-\FormF(Y,Y)$. Then there exist smooth functions $u, z$ orthogonal to $p$
such that $Y=u+z$ and
\[
 \FormG(u,u)\geq-2r,\qquad
 \|z\|_{\LLL^2(\mu)}^2\leq -\FormF(z,z)\leq r.
\]
\end{lemma}

\begin{proof}
Since $\mathcal A p=p$, the subspace $p^\perp$ is invariant under
$L=-\mathcal A$. Every eigenfunction $v$ in $p^\perp$ belongs to
$\HH$ and satisfies $\FormF(v,P)=0$. Hence
$\langle v,Lv\rangle=-\FormF(v, v)\ge0$ by Lemma~\ref{pre:kernel},
so $L$ is nonnegative on $p^\perp$.

Let $u$ denote the spectral projection of $Y$ onto the eigenspaces of $L$
with eigenvalues in $[0,1]$, and set $z=Y-u$. Both $u$ and $z$ are
smooth, since $u$ is a finite sum of smooth eigenfunctions. Define
\[E(v)=-\FormF(v, v).\]
By spectral orthogonality, together with the estimates $\lambda^2\le\lambda$ on
$[0,1]$ and $1<\lambda$ on the remaining spectrum in $p^\perp$, we obtain
\[
 E(u)+E(z)=r,\quad
 \|Lu\|_{\LLL^2(\mu)}^2\leq E(u)\quad {\rm and}\quad
 \|z\|_{\LLL^2(\mu)}^2\leq E(z).
\]
Aleksandrov's mixed discriminant inequality~\cite[Theorem~1.3]{Bochner}
yields the pointwise bound
\[\mathfrak d(u,u)\leq\mathfrak d(u,p)^2/\omega.\]
From the symmetry of mixed volumes together with that $0\le p-1\le p$, we have
\begin{align*}
 \FormF(u,u)-\FormG(u,u)
 &=\frac{1}{n\kappa_n}\int_{\FormS^{n-1}}(p-1)\mathfrak d(u,u)\,d\sigma\\
 &\leq\frac{1}{n\kappa_n}\int_{\FormS^{n-1}}
             \frac{p\,\mathfrak d(u, p)^2}{\omega}\,d\sigma
 =\|Lu\|_{\LLL^2(\mu)}^2\leq E(u).
\end{align*}
Consequently, we arrive at the estimate
\[\FormG(u, u)\geq -2 E(u)\geq -2r.\]
The proof is complete.
\end{proof}

\section{\normalfont\bfseries Proof of Main Results}\label{sec:proof}

\subsection{Proof of Theorem \texorpdfstring{\ref*{main}}{\ref{main}}}
\pushQED{\qed}%
\begin{proof}
We first prove the necessity. Assume the equality holds in~\eqref{AF}.
Put $f=h_K-ah_L$, where $a=\QQ(K,B)/\QQ(L,B)$.  Write
\[
 m=\SSS_{B,\CC},\qquad \Gamma=\supp m,\qquad \text{and}\quad
 \mu_i=\SSS^{E_i}_{\CC_{J_i}}, \quad i\in[s].
\]
By Lemma~\ref{pre:kernel}, to prove the equality in~\eqref{AF}, it  is equivalent to prove that
$f\in\ker\QQ$. We separate the proof  into five steps.

\ProofStep{1}{To determine the critical nonlinear contribution}
Let $\varphi_i$ and $g$ be as in~\eqref{f:correction}. By Lemmas~\ref{f:fiber} and~\ref{f:replace}, each $\varphi_i=h_{M_i}-h_{N_i}$
has zero $\mu_i$-mean on $E_i$. So, from the mixed volume integral formula,  the condition~(1) is followed. Moreover,
\[
 g=f-\sum_{i=1}^s\varphi_i\circ\FormP_{E_i}
\]
remains in the kernel under all simultaneous admissible replacements
supported on the respective $\supp\mu_i$. We will show that $g$ is linear on $\Gamma$.

\ProofStep{2}{To preserve the minimum error under discretization}
Let $\ell_{x_*}$ be the best linear approximation to $g$ in $\LLL^2(m)$. Let
\[
 G=\int uu^{\mathsf T}\,dm(u),\qquad \mathbf{b}=\int ug(u)\,dm(u),\qquad
 x_*=G^{-1}\mathbf{b},\qquad r=g-\ell_{x_*}.
\]
 Then $G$ is positive definite by Lemma~\ref{f:span}. Since $Gx_*=\mathbf{b}$, we have
\[
 \int ur\,dm=0.
\]
Expanding $(g-\ell_x)^2=(r-\ell_{x-x_*})^2$ and using the above identity, we obtain
\[
 \int(g-\ell_x)^2\,dm
 =\int r^2\,dm+(x-x_*)^{\mathsf T}G(x-x_*).
\]

To preserve both the minimizer $x_*$ and the minimum $\int r^2\,dm$ under discretization,
it suffices to choose a new mixed area measure $S$ satisfying
\begin{equation}\label{preserve}
 \int u r(u)\,dS(u)=0,\qquad
 \int r^2\,dS=\int r^2\,dm.
\end{equation}

Throughout the following replacements, we keep the function $r=g-\ell_{x_*}$ fixed. Put
\[
 w_0(u)=r(u)^2,\qquad w_j(u)=u_jr(u),\quad 1\le j\le n.
\]
Thus it suffices to preserve the integrals of $w_0,\ldots,w_n$ under each replacement.
Since $u\mapsto u_j$ is linear, it follows that  gives $w_j\in\HH$
for all $j$ by Lemma~\ref{f:products}.
Fix a maximal critical set $J_i$. For brevity, we omit the subscript $i$ in $E_i,d_i,k_i,\mu_i,\mathcal R_i$ and $\HHH_i$.
Let $m_\rho$ be the mixed area measure on $\FormS^{n-1}$ obtained by
replacing $\mu$ with an admissible measure $\rho$. By~\eqref{f:polar}, for $0\le j\le n$,
\[
 \int w_j\,dm_\rho=\frac{(d-1)!\,(k+1)!}{(n-1)!}
 \int_{\FormS(E)} \HHH(w_j,B,\mathcal R;z)\,d\rho(z).
\]

Consider the continuous map
\[
 z\longmapsto\big(z,zz^{\mathsf T},
             (\HHH(w_j,B,\mathcal R;z))_{j=0}^n\big),\qquad z\in\supp\mu.
\]
Since this map is continuous and $\supp\mu$ is compact, its image is compact.
Hence its average with respect to the probability measure $\mu/\mu(\FormS(E))$
belongs to the convex hull of its image. Since $zz^{\mathsf T}$ is a symmetric $d\times d$ matrix with trace one, it belongs to an affine subspace of dimension $d(d+1)/2-1$. Hence, the affine dimension of the image is at most
\[
 d+\left(\frac{d(d+1)}2-1\right)+(n+1)
 =d+\frac{d(d+1)}2+n.
\]
By Carath\'eodory's theorem~\cite[Chapter 1]{Schneider},
this average can be expressed as a convex combination of at most $d+d(d+1)/2+n+1$ points of the image.

Let $z_1,\ldots,z_N\in\supp\mu$ be the preimages of these points and let
$\alpha_1,\ldots,\alpha_N$ be the corresponding coefficients in the convex combination. Define
\[
 \lambda=\mu(\FormS(E))\sum_{l=1}^{N}\alpha_l\delta_{z_l},
\]
where $\delta_{z_l}$ denotes the Dirac measure at $z_l$. By construction,
\[
 \int_{\FormS(E)}z\,d\lambda(z)
 =\int_{\FormS(E)}z\,d\mu(z)=0
\]
and
\[
 \int_{\FormS(E)}zz^{\mathsf T}\,d\lambda(z)
 =\int_{\FormS(E)}zz^{\mathsf T}\,d\mu(z).
\]
Since $\supp\mu$ spans $E$, the latter matrix is positive definite.
Hence $\supp\lambda$ also spans $E$, and consequently $\lambda$ is admissible.
By Minkowski's existence theorem we may replace the $d-1$ bodies
by copies of a polytope in $E$ with surface area measure $\lambda$
and the origin in its relative interior.
By construction, this preserves all the integrals of the $w_j$.

Repeat for each remaining maximal critical set, updating $\mathcal R$ in $\HHH$
but keeping the $w_j$ fixed. For the resulting tuple $\CC'$,
$S=\SSS_{B,\CC'}$ satisfies~\eqref{preserve}.

\ProofStep{3}{Show that $g$ is linear on $\supp S$}
The replacements preserve criticality and the maximal critical sets.
Thus $\supp S$ spans $\R^n$ by Lemma~\ref{f:span}, and $x_*$ remains
the unique minimizer. The auxiliary measures of Section~\ref{u:tests}
change only the weights on the finite supports chosen in Step~2.
They are admissible and supported on the original $\supp\mu_i$.
Hence Lemma~\ref{f:replace} puts $g$ in the kernels of
$\QQ'=\FormV_n(\cdot,\cdot,\CC')$ and all its auxiliary forms.
Let $\QQ'_b$ range over $\QQ'$ and all its auxiliary forms, as in~\eqref{u:def}. Then
\[
 D_{\QQ'}(g)=\max_b|\QQ'_b(g,B)|+\sqrt{[-\QQ'(g,g)]_+}=0.
\]
Lemma~\ref{u:limit} gives $g=\ell_y$ on $\supp S$ for some $y\in\R^n$.
Only $S$ must satisfy~\eqref{preserve}. We need no estimate uniform
in the choice of discrete measures.

\ProofStep{4}{Show that $g=\ell_{x_*}$ on $\Gamma$}
By Step~3, $r=\ell_{y-x_*}$ on $\supp S$. It follows
from~\eqref{preserve} that
\[
 \int r^2\,dm=\int r^2\,dS
 =\left\langle y-x_*,\int ur(u)\,dS(u)\right\rangle=0.
\]
By continuity, $r=0$ on $\Gamma$. Hence $g=\ell_{x_*}$ there. This gives condition~(2) with $x=x_*$ and $\phi_i=\varphi_i$.

\ProofStep{5}{Normalize the representation and prove uniqueness}
By Lemma~\ref{f:span}, the matrix $G_i=\int zz^{\mathsf T}\,d\mu_i(z)$
is positive definite on $E_i$. Put $v_i=G_i^{-1}\int z\varphi_i(z)\,d\mu_i(z)$.
For the normalized representation, take
\[
 \phi_i=\varphi_i-\ell_{v_i},\qquad x=x_*+\sum_{i=1}^s v_i.
\]
Since $v_i\in E_i$, this preserves condition (2). Translating $M_i$
by $-v_i$ realizes the subtraction and preserves condition (1).
By construction, $\int z\phi_i(z)\,d\mu_i(z)=0$ for every $i$.

To prove uniqueness, subtract two normalized representations and denote
the differences again by $x,\phi_i$. Then
\[
 \ell_x+\sum_i\phi_i\circ \FormP_{E_i}=0\quad\text{on }\Gamma,\qquad
 \int\phi_i\,d\mu_i=0,\quad \int z\phi_i(z)\,d\mu_i(z)=0 .
\]
Fix $i$. Since $\mu_i$ is centered, the last identity implies that
$\rho=(1+\varepsilon\phi_i)\mu_i$ is centered. For sufficiently
small $\varepsilon>0$ its density is strictly positive, so $\rho$
is admissible. The same holds for $\mu_i-t\rho$ when $t>0$ is small.
With only $J_i$ replaced, \eqref{f:polar} gives
$m=t m_\rho+m_{\mu_i-t\rho}$ by testing against the dense space $\HH$.
In particular, $\supp m_\rho\subseteq\Gamma$.
Integrate the first identity above against $m_\rho$. The linear term
has integral zero. For $j\ne i$ the intrinsic measure is unchanged,
so the corresponding integral vanishes by~\eqref{f:product}. For
index $i$ the coefficient in~\eqref{f:product} with $X=B$ is positive
by Lemma~\ref{f:span}. Consequently,
\[
 0=\int\phi_i\,d\rho=\varepsilon\int\phi_i^2\,d\mu_i,
\]
and $\phi_i=0$ on $\supp\mu_i$. Applying ~\ref{pre:abs} to $E_i$,
$|\phi_i|$ is also a difference of support functions. Applying
\eqref{f:product} to $|\phi_i|$,  it follows that  the  tuple gives
$\int|\phi_i\circ\FormP_{E_i}|\,dm=0$. By continuity, each $\phi_i\circ\FormP_{E_i}$ vanishes on $\Gamma$. Hence $\ell_x=0$ there and $x=0$
by Lemma~\ref{f:span}.

 In the following, we prove the sufficiency. Assume that the conditions~(1) and~(2) hold.
From the mixed volume integral formula in $E_i$ and the condition~(1), it follows that
\[
 \int_{\FormS(E_i)}\phi_i\,d\mu_i
 =d_i\bigl(\FormV_{E_i}(M_i,\CC_{J_i})
           -\FormV_{E_i}(N_i,\CC_{J_i})\bigr)=0
 \qquad (i\in[s]),
\]
where $d_i=\dim E_i$. By~\eqref{f:product}, it follows  that
$\phi_i\circ\FormP_{E_i}\in\ker\QQ$ for every $i$.
Combining the condition~(2), we conclude that
\[
 f-\ell_x-\sum_{i=1}^s\phi_i\circ\FormP_{E_i}
\]
vanishes on $\Gamma$ and  belongs to $\ker\QQ$.  By the translation
invariance, $\ell_x\in\ker\QQ$ and so $f\in\ker\QQ$. From Lemma~\ref{pre:kernel},
it  yields the equality in~\eqref{AF}.\popQED

For  the planar case, there are no reference bodies.
Assume $f\in\ker\QQ$. From the planar mixed area formula,  we have
\[
 0=2\QQ(f,w)=\int_0^{2\pi}f(\theta)\bigl(w''(\theta)+w(\theta)\bigr)\,d\theta
\]
for every smooth $2\pi$-periodic function $w$
\cite[Chapters 2 and 4]{Schneider}. Taking $w(\theta)=\cos k\theta$ and $w(\theta)=\sin k\theta$,
$k=0,1,\ldots$, we see that all Fourier coefficients of $f$ vanish except possibly those of order one. Hence
\[
 f(\theta)=x_1\cos\theta+x_2\sin\theta
\]
for some $x_1,x_2\in\mathbb R$. Thus $f$ is the restriction of a linear function to $\FormS^1$.
\end{proof}

We now give two criteria to test the equality in~\eqref{AF}. Let $\CC$ be critical
and each $C_i$ containing the origin in its relative interior, and let $K,L$
be convex bodies with $\FormV_n(K,L,\CC)>0$. Put
\[
 m=\SSS_{B,\CC},\qquad \Gamma=\supp m,\qquad
 G=\int uu^{\mathsf T}\,dm(u).
\]
For $f=h_K-ah_L$,  $a=\QQ(K,B)/\QQ(L,B)$, define $g$ by~\eqref{f:correction}.
In particular, $g=f$ if $\CC$ is supercritical.
Let $\ell_{x_*}$ be the best linear approximation to $g$ in $\LLL^2(m)$
and  $r=g-\ell_{x_*}$. Hence, the  equality in~\eqref{AF} holds
if and only if $r=0$ on $\Gamma$. Write
$v(u)=(u_1,\ldots,u_n,g(u))^{\mathsf T}$. Choose convex bodies
$U,V$ such that $g=h_U-h_V$.

\begin{corollary}
Each of the following two identities is equivalent to the equality in~\eqref{AF}.
\begin{align*}
 &\det\left(\int vv^{\mathsf T}\,dm\right)=0,\\
 &\FormV_n(\conv(U\cup(V+x_*)),B,\CC)=\FormV_n(U,B,\CC).
\end{align*}
\end{corollary}
\begin{proof}

Since $x_*=G^{-1}\mathbf b$ and $r=g-\ell_{x_*}$, we have
\[
\begin{aligned}
\det\left(\int vv^{\mathsf T}\,dm\right)
&=\det
\begin{pmatrix}
G & \mathbf b\\
\mathbf b^{\mathsf T} & \displaystyle\int g^2\,dm
\end{pmatrix}\\
&=\det G\left(\int g^2\,dm
-\mathbf b^{\mathsf T}G^{-1}\mathbf b\right)\\
&=\det G\int r^2\,dm.
\end{aligned}
\]
By the definition of $a$, we have $\QQ(f,B)=0$. It follows from Lemma~\ref{f:replace}
that $\QQ(g,B)=\QQ(f,B)=0$. Hence, by the mixed volume integral formula and translation invariance,
\[
 \int r\,dm
 =n\QQ(g-\ell_{x_*},B)=0.
\]
Since $g=h_U-h_V$, we have
\[
\begin{aligned}
 h_{\conv(U\cup(V+x_*))}
 &=\max\{h_U,h_V+\ell_{x_*}\}\\
 &=h_U+[-r]_+.
\end{aligned}
\]

Consequently,
\[
\begin{aligned}
 &\FormV_n(\conv(U\cup(V+x_*)),B,\CC)
 -\FormV_n(U,B,\CC)\\
 &\qquad=\frac1n\int[-r]_+\,dm\\
 &\qquad=\frac1{2n}\int(|r|-r)\,dm\\
 &\qquad=\frac1{2n}\int|r|\,dm.
\end{aligned}
\]
Since $G$ is positive definite and $r$ is continuous, each of the two identities is equivalent
to $r=0$ on $\Gamma=\supp m$. This completes the proof.
\end{proof}

If $K,L$ and all the reference bodies are origin-symmetric, the functions $\varphi_i$ in~\eqref{f:correction} can also be expressed
in terms of projections. For $z\in \FormS(E_i)$, let $E(z)=T_i\oplus\R z$
and  $\FormP_{E(z)}$ act on differences by restriction to $E(z)$. Then
\[
 \varphi_i(z)=\frac{k_i+1}{2p_i(B)}
 \FormV_{E(z)}(\FormP_{E(z)} f,\FormP_{E(z)}B,\FormP_{E(z)}\mathcal R_i).
\]
Indeed, integrating the lengths of the projected fibers gives
$\III_z(Z)+\III_{-z}(Z)=\vol_{k_i+1}(\FormP_{E(z)} Z)$, and for symmetric $Z$ the
two integrals coincide by $y\mapsto-y$. Polarizing this identity gives
the desired formula. Moreover, $g$ and $m$ are even. Thus $\mathbf{b}=0$ and $x_*=0$.

\subsection{Proof of Theorem \texorpdfstring{\ref*{s:stability}}{\ref{s:stability}}}

\begin{proof}
We argue by induction on the number of reference bodies different from $B$ and separate
the proof into 4 steps.

\ProofStep{1}{To estimate mixed terms}
By the mixed volume integral formula and the monotonicity of mixed volumes,
for any $f\in\HH$ and any convex body $N\subseteq B$, we have
\[
\begin{aligned}
 \FormF(|f|,N)
 &=\frac1{n\kappa_n}
 \int_{\FormS^{n-1}}|f|\,d\SSS_{N,\CC}\\
 &\leq\|f\|_\infty\FormF(B,N)\\
 &\leq\|f\|_\infty\FormF(B,B).
\end{aligned}
\]
It follows that $T_{\FormF}$ is a seminorm on $\HH$ and
\[
 T_{\FormF}(f)\leq\FormF(B,B)\|f\|_\infty.
\]

Let $d\bar\sigma=d\sigma/(n\kappa_n)$. From $|\ell_x|=h_{[-x,x]}$ and the
monotonicity in the reference bodies, we have
$\FormF(|\ell_x|,B)\geq\int|\ell_x|\,d\bar\sigma=c_n|x|$,
 $c_n>0$. Taking $N=B$ in the definition of $T_{\FormF}$ and using the inequality
$|f-\ell_x|\geq|\ell_x|-|f|$, we obtain
\[
T_{\FormF}(f-\ell_x) \geq\FormF(|f-\ell_x|,B) \geq\FormF(|\ell_x|,B)-\FormF(|f|,B) \geq c_n|x|-\FormF(|f|,B).
\]
Note that for any $x,y\in\R^n$,
\[
\big|T_{\FormF}(f-\ell_x)-T_{\FormF}(f-\ell_y)\big|\leq T_{\FormF}(\ell_{x-y})\leq\FormF(B,B)|x-y|.
\]
Thus $T_{\FormF}(f-\ell_x)$ is continuous in $x$ and tends to infinity as $|x|\to\infty$.
Hence, the minimum is attained.

Let $\mathsf{J}$ be a bilinear form on $\HH$ defined by
\[
 \mathsf{J}(f,g)=\frac{1}{\kappa_n}\FormV_n(f,g,C_1,\ldots,C_{n-2}),
\]
where $B\subseteq C_i\subseteq RB$ for $1\leq i\leq n-2$.
We first establish an estimate which will be used repeatedly below.
Let $H$ be a convex body with $b:=\mathsf{J}(H,H)>0$.
Let $w\in\HH$, and $\tau\geq0$ with $\mathsf{J}(w,w)\geq-\tau^2$. For any convex body $N$ with
$\mathsf{J}(N,N)\geq0$,  from ~\eqref{CS}  and  $\sqrt{t^2+\tau^2}\leq |t|+\tau$, it follows that
\begin{equation}\label{s:cs}
 |\mathsf{J}(w,N)|\leq \mathsf{J}(N,H)\left(\frac{2|\mathsf{J}(w,H)|}{b}+\frac{\tau}{\sqrt b}\right).
\end{equation}
To use ~\eqref{s:cs} below, we always assume $B\subseteq H\subseteq RB$
and $N\subseteq RB$. Hence, by the monotonicity of mixed volumes,
\[
 b=\mathsf{J}(H,H)\geq1
 \quad\text{and}\quad
 \mathsf{J}(N,H)\leq R^n=M.
\]

\ProofStep{2}{To deal with the case of the unit ball}
In this Step and the following Step 3, we assume that $f$ and $h_{C_i}$ are of class $\CCC^\infty$
and that $H_{h_{C_i}}>0$ for $1\leq i\leq n-2$. Suppose that $C_1=\cdots=C_{n-2}=B$. Since $H_{h_B}=\mathrm{id}$,
for any smooth function $g$ on $\FormS^{n-1}$, we have
\[
 \det(H_g,\mathrm{id},\ldots,\mathrm{id})=\frac{\operatorname{tr}H_g}{n-1}=g+\frac{\Delta_{\FormS^{n-1}}g}{n-1}.
\]
Hence, by the mixed volume integral formula, the density formula for mixed area measures and integration by parts, we obtain
\[
 \FormF(f,g) =\int f\left(g+\frac{\Delta_{\FormS^{n-1}}g}{n-1}\right)d\bar\sigma =\int\left(fg-\frac{\langle\nabla f,\nabla g\rangle}{n-1}\right)d\bar\sigma.
\]

To estimate $\FormF(f,f)$, we consider the orthogonal decomposition
\[
 f=m_0+\ell_x+v
\]
in $\LLL^2(\bar\sigma)$, where $m_0=\int f\,d\bar\sigma=\FormF(f,B)$ and $v$ is orthogonal to all constant and linear functions.
By translation invariance and the above identity,
\[
 \FormF(f,f)=m_0^2+\|v\|_2^2-\frac1{n-1}\int|\nabla v|^2\,d\bar\sigma.
\]
Since the eigenvalues of $-\Delta_{\FormS^{n-1}}$ are $k(k+n-2)$, $k=0,1,\ldots$,
and the first two eigenspaces consist of constant and linear functions, respectively, we have
\[
 \int|\nabla v|^2\,d\bar\sigma\geq2n\|v\|_2^2.
\]

Letting $d=D_{\FormF}(f)$ and using the Cauchy--Schwarz inequality, we obtain
\[
 \|v\|_2^2\leq\frac{n-1}{n+1}\big(m_0^2-\FormF(f,f)\big)\leq d^2,\qquad
 \FormF(|f-\ell_x|,B)\leq(m_0^2+\|v\|_2^2)^{1/2}\leq\sqrt2\,d.
\]
From Lemma~\ref{pre:abs} and  translation invariance, it follows that for $w=|f-\ell_x|$,
$\FormF(w,w)=\FormF(f,f)\geq-d^2$. Since $\FormF(N,B)\leq1$ with
$N\subseteq B$ and \eqref{s:cs} with $H=B$,  it follows that
$T_{\FormF}(f-\ell_x)\leq(2\sqrt2+1)d$. This proves the initial estimate with $K_0=4$.

\ProofStep{3}{To establish the recurrence relation}
Let $0\leq j<n-2$. Assume that
\[
 \min_{x\in\R^n}T_{\FormF}(f-\ell_x)\leq K_jD_{\FormF}(f)
\]
whenever at most $j$ of the reference bodies $C_1,\ldots,C_{n-2}$ differ from $B$.
We shall prove that the same inequality holds with $K_j$ replaced by $K_{j+1}$
whenever at most $j+1$ of the reference bodies differ from $B$.

Since $K_{j+1}\geq K_j$, it suffices to consider the case where exactly $j+1$ of the reference bodies differ from $B$.
Without loss of generality, write $\CC=(P,\mathcal R)$, where $P\ne B$, and adopt the notation of Section~\ref{s:lemmas}. Write $p=h_P$ and $d=D_{\FormF}(f)$. Let
\[
 a=\frac{\FormF(f,P)}{\FormF(P,P)}
 \quad\text{and}\quad Y=f-ap.
\]
Then $\FormF(Y,P)=0$. Using~\eqref{s:cs} with $H=B$, we have
$|\FormF(f,P)|\leq2Md$, and therefore $|a|\leq2Md$. From Lemma~\ref{pre:kernel},  it follows that
\[
 0\leq r:=-\FormF(Y,Y)
 =\frac{\FormF(f,P)^2}{\FormF(P,P)}-\FormF(f,f)\leq(2M+1)^2d^2.
\]

Since $\langle Y,p\rangle_{\LLL^2(\mu)}=\FormF(Y,P)=0$, we may
decompose $Y=u+z$ as in Lemma~\ref{s:split}.
Then,  $|z|\in\HH$ by Lemma~\ref{pre:abs}. Since $p$ is smooth and $\mathcal A p=p$,
applying~\eqref{s:integral} with $f=|z|$ and $g=p$,  it follows that
\[
 \FormF(|z|,P)=\langle |z|,\mathcal A p\rangle_{\LLL^2(\mu)}=\langle |z|,p\rangle_{\LLL^2(\mu)}.
\]
By the Cauchy--Schwarz inequality and Lemma~\ref{s:split}, we obtain
\[
 \FormF(|z|,P)\leq\|z\|_{\LLL^2(\mu)}\|p\|_{\LLL^2(\mu)}\leq\sqrt{r\FormF(P,P)}.
\] Also
Meanwhile, by Lemmas~\ref{pre:abs}
and~\ref{s:split}, we have $\FormF(|z|,|z|)=\FormF(z,z)\geq-r$. Thus, using ~\eqref{s:cs} with $H=P$, we have
$T_{\FormF}(z)\leq3M\sqrt r$.

Applying  the induction to $u=f-ap-z$, we have
\[
 |\FormG(u,P)|=|\FormF(u,B)|
 \leq d+|a|\FormF(P,B)+T_{\FormF}(z)
 \leq d+2M^2d+3M\sqrt r\leq12M^2d.
\]
Since $\FormG(u,u)\ge-2r$, applying~\eqref{s:cs} to $\FormG$
with $H=P$, $N=B$ and $\tau=\sqrt{2r}$, we  obtain
\[
 D_{\FormG}(u)\leq2M|\FormG(u,P)|+(M+1)\sqrt{2r}\leq34M^3d,
\]
where we used $\sqrt r\le3Md$ and $24+6\sqrt2<34$. Since exactly $j$ of the reference bodies in $(B,\mathcal R)$ differ from $B$,
it follows from the induction assumption that there exists $x\in\R^n$ such that
\[
 T_{\FormG}(u-\ell_x)\leq K_jD_{\FormG}(u).
\]

Let $w=|Y-\ell_x|$. By symmetry,
$\FormF(|u-\ell_x|,B)=\FormG(|u-\ell_x|,P)$. Since $P/R\subseteq B$,
\[
 \FormF(w,B)\leq\FormG(|u-\ell_x|,P)+T_{\FormF}(z)
 \leq34RK_jM^3d+3M\sqrt r.
\]
By Lemma~\ref{pre:abs} and translation invariance,
$\FormF(w,w)=\FormF(Y,Y)=-r$. Since $T_{\FormF}(ap)\leq|a|M$,
by subadditivity and~\eqref{s:cs} with $H=B$, it follows that
\begin{align*}
 T_{\FormF}(f-\ell_x)
 &\leq M\big(2\FormF(w,B)+\sqrt r\big)+|a|M\\
 &\leq68RM^4K_jd+M(6M+1)\sqrt r+2M^2d\\
 &\leq(68RM^4K_j+23M^3)d,
\end{align*}
where $M(6M+1)(2M+1)+2M^2\leq23M^3$. This proves the desired estimate with $K_{j+1}=68RM^4K_j+23M^3$, completing the induction.
Since $K_0=4$ and $M=R^n$, the constant $K_{n-2}$ depends only on $n$ and $R$.
This observation will be used in the following approximation argument.

\ProofStep{4}{To remove the smoothness assumptions}
Let $\{\eta_k\}$ be a nonnegative smooth approximate identity on $\mathrm{SO}(n)$
and let $d\vartheta$ be the normalized Haar measure on $\mathrm{SO}(n)$. Define
\[
 h_{i,k}(u)=\int_{\mathrm{SO}(n)}h_{C_i}(\vartheta^{-1}u)\eta_k(\vartheta)\,d\vartheta,
 \qquad u\in\FormS^{n-1}.
\]
Then $h_{i,k}$ are smooth support functions and converge uniformly to $h_{C_i}$ as $k\to\infty$.
Moreover, since $B\subseteq C_i\subseteq RB$, we have $1\leq h_{i,k}\leq R$. Let $0<\varepsilon_k<1$ with $\varepsilon_k\to0$. Define the convex bodies $C_{i,k}$ by
\[
 h_{C_{i,k}}=(1-\varepsilon_k)h_{i,k}+\varepsilon_k h_B.
\]
Then $h_{C_{i,k}}$ converges uniformly to $h_{C_i}$ as $k\to\infty$. Moreover,
\[
 1\leq h_{C_{i,k}}\leq R
 \quad\text{and}\quad
 H_{h_{C_{i,k}}}=(1-\varepsilon_k)H_{h_{i,k}}+\varepsilon_k\,\mathrm{id}
 \geq\varepsilon_k\,\mathrm{id}.
\]

Let $\FormF_k$ be the normalized mixed volume form associated with $C_{1,k},\ldots,C_{n-2,k}$. Write $f=h_K-h_L$ for some convex bodies $K,L$. Applying the above convolution process to $h_K$ and $h_L$, we obtain smooth support functions $h_{K_k}$ and $h_{L_k}$ converging uniformly to $h_K$ and $h_L$, respectively.

Let
\[
 f_k=h_{K_k}-h_{L_k}.
\]
Then $f_k$ converges uniformly to $f$. By the multilinearity and continuity of mixed volumes, we have
\[
 D_{\FormF_k}(f_k)\longrightarrow D_{\FormF}(f),
 \quad\text{as }k\to\infty.
\]

For each $k$, choose a minimizer $x_k$. By Step~1 and the smooth case,
\[
 c_n|x_k|-M\|f_k\|_\infty\leq T_{\FormF_k}(f_k-\ell_{x_k})
 \leq K_{n-2}D_{\FormF_k}(f_k).
\]
Since $f_k$ converges uniformly to $f$ and $D_{\FormF_k}(f_k)\to D_{\FormF}(f)$,
the above inequality implies that the sequence $\{x_k\}$ is bounded.
Hence, by passing to a subsequence if necessary, we may assume that $x_k\to x$ for some $x\in\R^n$.
Since $f_k\to f$ uniformly and $x_k\to x$, we have
\[
 \big\||f_k-\ell_{x_k}|-|f-\ell_x|\big\|_\infty
 \leq\|f_k-f\|_\infty+|x_k-x|\longrightarrow0.
\]

Meanwhile, for any fixed convex body $N\subseteq B$, it follows from Lemma~\ref{pre:weak-convergence} that
\[
 \SSS_{N,C_{1,k},\ldots,C_{n-2,k}}\longrightarrow\SSS_{N,\CC}
 \quad\text{weakly}.
\]
Hence, by the mixed volume integral formula,
\[
 \FormF(|f-\ell_x|,N)=\lim_{k\to\infty}\FormF_k(|f_k-\ell_{x_k}|,N)\leq\lim_{k\to\infty}K_{n-2}D_{\FormF_k}(f_k)=K_{n-2}D_{\FormF}(f).
\]
Since $x$ is independent of $N$, taking the supremum over all convex bodies $N\subseteq B$,  the desired estimate is obtained.

Finally, if $f\in\ker\FormF$, then $D_{\FormF}(f)=0$.
By the estimate just proved, there exists $x\in\R^n$ such that $T_{\FormF}(f-\ell_x)=0$.
Taking $N=B$ in the definition of $T_{\FormF}$, we obtain
\[
 \frac{1}{n\kappa_n}\int_{\FormS^{n-1}}|f-\ell_x|\,d\SSS_{B,\CC}=\FormF(|f-\ell_x|,B)\leq T_{\FormF}(f-\ell_x)=0.
\]
From the continuity of $f-\ell_x$, it implies that $f=\ell_x$ on $\supp\SSS_{B,\CC}$. This completes the proof.
\end{proof}

In the following Corollary, assume the conditions of Theorem~\ref{s:stability} hold.
\begin{corollary}\label{s:deficit}
Let $K,L$ be convex bodies such that
$\FormF(K,L)>0$ and $\FormF(L,L)>0$. Write
\[
 \Delta=\FormF(K,L)^2-\FormF(K,K)\FormF(L,L),\qquad
 a=\frac{\FormF(K,B)}{\FormF(L,B)}.
\]
Then the distance from $h_K-ah_L$ to the linear functions in the
seminorm $T_{\FormF}$ satisfies
\[
 \min_{x\in\R^n} T_{\FormF}(h_K-a h_L-\ell_x)
 \leq K_{n-2}\sqrt{\frac{\Delta}{\FormF(L,L)}}.
\]
\end{corollary}
\begin{proof}
By Lemma~\ref{pre:kernel}, $\FormF(K,B)>0$ and $\FormF(L,B)>0$, so $a$ is well defined and positive.
Put $f=h_K-ah_L$. By the definition of $a$, we have $\FormF(f,B)=0$. Moreover, by bilinearity,
\[
 \FormF(f,L)^2-\FormF(f,f)\FormF(L,L)=\FormF(K,L)^2-\FormF(K,K)\FormF(L,L)=\Delta.
\]
Since $\Delta\geq0$ by the Aleksandrov--Fenchel inequality and $\FormF(L,L)>0$, it follows that
\[
 D_{\FormF}(f)^2=[-\FormF(f,f)]_+\leq\frac{\Delta}{\FormF(L,L)}.
\]
The desired estimate now follows from Theorem~\ref{s:stability}.
\end{proof}

Corollary~\ref{s:deficit} provides an independent proof of the necessity of the equality condition
in the Aleksandrov--Fenchel inequality when all the reference bodies are full-dimensional.
Indeed, by translating and dilating the reference bodies, we may assume that
$B\subseteq C_i\subseteq RB$ for $1\leq i\leq n-2$, since these operations leave both
$a$ and $\supp\SSS_{B,\CC}$ unchanged.

Suppose that $\FormF(K,L)>0$ and equality holds in~\eqref{AF}. Then
\[
 \FormF(K,K)\FormF(L,L)=\FormF(K,L)^2>0,
\]
so that $\FormF(L,L)>0$. Since $\Delta=0$, Corollary~\ref{s:deficit} yields
\[
 T_{\FormF}(h_K-ah_L-\ell_x)=0
\]
for some $x\in\R^n$. As in the proof of Theorem~\ref{s:stability}, we conclude that
\[
 h_K-ah_L=\ell_x\quad\text{on }\supp\SSS_{B,\CC}.
\]

\subsection{Examples}
In the following examples, we write
\[
 \QQ(X,Y)=\FormV_n(X,Y,\CC),
\]
where $n$ and $\CC$ denote the original dimension and the original collection of reference bodies, respectively.

\begin{example}
Let $n\ge3$ and $D$ be the unit ball in $\R^{n-1}$. Take
\[
 T=\{(w,s):s\ge0,\ w\in sD\},\quad L=T\cap\{s\le1\},
 \quad K=L\cap\{s\ge\delta\},\qquad 0<\delta<1 .
\]
If $0\in C_j\subseteq T$ for each $j$, then $\QQ(K,K)=\QQ(K,L)=\QQ(L,L)$.

Indeed, for any convex body $M\subseteq T$ containing zero and any $t\ge0$,
\[
 tK+M=(tL+M)\cap\{s\ge t\delta\}.
\]
For the reverse inclusion, take $x\in tL$, $y\in M$ with $x+y$
of height at least $t\delta$. If $x$ has height less than $t\delta$,
move along $[x,x+y]\subset T$ to height $t\delta$. The new point lies
in $tK$ and the remaining displacement lies in $M$. Below $t\delta$,
the section of $tL+M$ at height $s\ge0$ is $sD$, since $0\in M$
and $tL+M\subseteq T$. Truncation thus removes volume
$\vol_{n-1}(D)(t\delta)^n/n$. Set $M=s_0L+\sum_js_jC_j$.
Since $n\ge3$, comparison of the coefficients of
$ts_0\prod_j s_j$ and $t^2\prod_j s_j$ proves the claim.
The common value is positive for full-dimensional $C_j$.
Yet $K,L$ are not homothetic, as their bottom faces have different dimensions.

For $u=(u',u_n)$ one has $h_K(u)-h_L(u)=\delta\min\{0,u_n+|u'|\}$.
Where this difference is negative, all $h_{C_j}$ vanish. By locality
of mixed area measures~\cite[lemma following (2)]{Hull}, replacing
one $C_j$ by $\{0\}$ leaves the measure unchanged on this open set.
Hence $h_K=h_L$ on $\supp \SSS_{B,\CC}$.

For example, let $n=4$, $\delta=1/3$ and take $C_1,C_2$ to be
cones with vertex zero over centered balls of radii $3/4,1/2$
in the hyperplane $s=1$. The common value is $\pi/4$. Indeed, for
$p,b,c\ge0$, the section radius of $pL+bC_1+cC_2$ is maximized
by allocating height in decreasing order of slope. Only the last
interval contributes to the terms involving $c$, through the integral
\[
 \frac{4\pi}{3}\int_0^c(p+3b/4+t/2)^3\,dt .
\]
The coefficient of $p^2bc$ is $3\pi=12\QQ(L,L)$.
\end{example}

In  the next example, let $P=[0,1]^n$ and
$K=P\cap\{\sum_j x_j\ge\delta\}$, $0<\delta<1$. Then
$\vol_n(sP+tK)=(s+t)^n-(t\delta)^n/n!$ for $s,t\ge0$.

Indeed, if $x\in(s+t)P$ and $\sum_jx_j\ge t\delta$, then
$y_j=\min(t,x_j)$ gives $y\in tK$ and $x-y\in sP$.
Comparing coefficients, it gives equality for $n\ge3$ and
$L=C_1=\cdots=C_{n-2}=P$ (cf.~\cite[Example 2.9]{SVH}).
Since $\QQ(K,P)=\QQ(P,P)=1$, it follows that 
$\SSS_{K,\CC}=\SSS_{P,\CC}$ by Lemma~\ref{pre:kernel}.

\begin{example}
For the standard orthonormal basis $(e_1,\ldots,e_5)$ of $\R^5$, let
\[
 E_1=\spanop(e_1,e_2),\quad E_2=\spanop(e_3,e_4),\quad
 E_3=\spanop(e_5,e_1+e_3).
\]
Let $D_i$ be the unit disk in $E_i$ and $C_i$ a closed half-disk
cut off by a diameter, with $C_1$ in $\{\langle x,e_2\rangle\ge0\}$.
Put $c=(\pi+2)/\pi$ and
\[
 K=B+\sum_{i=1}^3 cC_i,\qquad L=B+\sum_{i=1}^3D_i .
\]
Any two planes span a four-dimensional space, whereas all three span
the whole space. Thus the maximal critical sets for $(C_1,C_2,C_3)$ are
the singletons, although the sum of the three planes is not direct. In each
plane
\[
 \FormV_{E_i}(cC_i,C_i)=c\pi/2=(\pi+2)/2=\FormV_{E_i}(D_i,C_i),
\]
the last quantity being half the perimeter of $C_i$.
It follows from~\eqref{f:product} that $\QQ(K,X)=\QQ(L,X)$ for every $X$.
Thus equality holds, with $\QQ(L,L)>0$ by Lemma~\ref{pre:rank}. If $K$
and $L$ were homothetic, taking $X=B$ would give ratio one. However,
their widths in the direction $e_2$ differ by $c-2\ne0$.
\end{example}

\begin{example}
In $\R^4$, take $C_1=[0,e_4]$ and $C_2=B$. Put $E=e_4^\perp$ and
let $D=B\cap E$. Lemma~\ref{pre:rank} gives
$\QQ(X,Y)=\FormV_E(\FormP_E X,\FormP_E Y,D)/4$.
For $K=D+[0,e_4]$ and $L=D+[0,2e_4]$, both projections equal $D$.
Thus each projected mixed volume is $4\pi/3$ and
$\QQ(K,K)=\QQ(K,L)=\QQ(L,L)=\pi/3$. The two bodies have the same horizontal widths but different vertical widths.
\end{example}

\begingroup
\hypersetup{linkcolor=blue,citecolor=black,urlcolor=black}
\renewcommand{\bibliofont}{\linespread{1}\fontsize{9}{10.8}\selectfont}
\makeatletter
\renewcommand{\@biblabel}[1]{[#1]}
\renewcommand{\section}{\@startsection{section}{1}{\z@}%
  {1.7\linespacing}{.95\linespacing}{\normalfont\bfseries\centering}}
\makeatother

\endgroup
\end{document}